\documentclass[11pt,a4paper]{scrartcl}
\KOMAoptions{numbers=noenddot}

\usepackage{authblk}
\usepackage{multirow}%
\usepackage{mathrsfs}%
\usepackage{xcolor}%
\usepackage{textcomp}%
\usepackage{manyfoot}%
\usepackage{booktabs}%
\usepackage{algorithm}%
\usepackage{algorithmicx}%
\usepackage{algpseudocode}%
\usepackage{listings}%

\usepackage[utf8]{inputenc}
\usepackage{amsmath}
\usepackage{amsfonts}
\usepackage{amssymb}
\usepackage{amsthm}
\usepackage{graphicx}
\usepackage{enumitem}
\usepackage{lmodern}
\usepackage{microtype}
\usepackage[english]{babel}
\usepackage{xspace}		
\usepackage[autostyle]{csquotes} 
\usepackage{xpatch} 
\usepackage{url} 

\usepackage[
style=numeric,    		
isbn=false,                
url=false,
doi=true,
pagetracker=true,          
maxbibnames=6,            
maxcitenames=3,            
giveninits=true,			
autocite=inline,           
block=space,               
date=comp,                
dateabbrev=false,			
backend=biber,
sorting=nyt
]{biblatex}
\DeclareFieldFormat[article,incollection,inproceedings,thesis,misc]{citetitle}{#1\midsentence} 
\DeclareFieldFormat[article,incollection,inproceedings,thesis,misc]{title}{#1\midsentence}
\DeclareFieldFormat{titlecase}{\MakeSentenceCase*{#1}} 
\DeclareFieldFormat{titlecase}{\MakeTitleCase{#1}}

\newrobustcmd{\MakeTitleCase}[1]{%
	\ifthenelse{\ifcurrentfield{booktitle}\OR\ifcurrentfield{booksubtitle}%
		\OR\ifcurrentfield{maintitle}\OR\ifcurrentfield{mainsubtitle}%
		\OR\ifcurrentfield{journaltitle}\OR\ifcurrentfield{journalsubtitle}%
		\OR\ifcurrentfield{issuetitle}\OR\ifcurrentfield{issuesubtitle}%
		\OR\ifentrytype{book}\OR\ifentrytype{mvbook}\OR\ifentrytype{bookinbook}%
		\OR\ifentrytype{booklet}\OR\ifentrytype{suppbook}%
		\OR\ifentrytype{collection}\OR\ifentrytype{mvcollection}%
		\OR\ifentrytype{suppcollection}\OR\ifentrytype{manual}%
		\OR\ifentrytype{periodical}\OR\ifentrytype{suppperiodical}%
		\OR\ifentrytype{proceedings}\OR\ifentrytype{mvproceedings}%
		\OR\ifentrytype{reference}\OR\ifentrytype{mvreference}%
		\OR\ifentrytype{report}\OR\ifentrytype{thesis}}
	{#1}
	{\MakeSentenceCase{#1}}}
\renewrobustcmd*{\bibinitdelim}{\,} 
\xpatchbibdriver{online}{\usebibmacro{date}}{}{}{}
\xpatchbibdriver{online}{ \usebibmacro{addendum+pubstate}}{\addcomma\space\usebibmacro{publisher+location+date}\newunit\newblock\usebibmacro{addendum+pubstate}}{}{} 

\renewbibmacro*{doi+eprint+url}{%
    \printfield{doi}%
    \newunit\newblock
    \iftoggle{bbx:eprint}{%
        \usebibmacro{eprint}%
    }{}%
    \newunit\newblock
    \iffieldundef{doi}{%
        \iffieldundef{eprint}{%
            \usebibmacro{url+urldate}%
        }{}%
    }{}%
}
\bibliography{bib}  
\usepackage[hidelinks]{hyperref}
\usepackage[capitalise,noabbrev]{cleveref}
\crefformat{equation}{#2(#1)#3}
\crefmultiformat{equation}{(#2#1#3)}{ and~(#2#1#3)}{, (#2#1#3)}{ and~(#2#1#3)}

\DeclareMathOperator{\add}{add}

\DeclareMathOperator{\dd}{dd}
\DeclareMathOperator{\dt}{dt}
\DeclareMathOperator{\degalg}{\deg_{alg}}
\DeclareMathOperator{\GL}{GL}
\DeclareMathOperator{\nl}{nl}
\DeclareMathOperator{\rank}{rank}
\DeclareMathOperator{\RM}{RM}
\DeclareMathOperator{\Span}{span}

\DeclareMathOperator{\supp}{supp}
\DeclareMathOperator{\tr}{tr}

\DeclareMathOperator{\wt}{wt}

\newcommand{\F}{\mathbb{F}}
\newcommand{\Fp}{\mathbb{F}_2}
\newcommand{\Fpn}{\mathbb{F}_{2^n}}
\newcommand{\Fpnv}{\mathbb{F}_2^n}

\newcommand{\Fpmv}{\mathbb{F}_2^m}

\newcommand{\Z}{\mathbb{Z}}

\newcommand{\A}{\mathcal{A}}

\newcommand{\Nu}{\mathcal{N}}
\newcommand{\U}{\mathcal{U}}
\newcommand{\W}{\mathcal{W}}

\newcommand{\qbinom}[3][q]{{\genfrac[]{0pt}{}{#2}{#3}}_{#1}}
\newcommand{\set}[1]{\left\{#1\right\}}

\usepackage{xparse}           
\usepackage[normalem]{ulem}   

\NewDocumentCommand{\Domingo}{m g}{%
  \textcolor{purple}{(D: #1)}%
  \IfValueT{#2}{ \sout{#2}}%
}

\newtheorem{theorem}{Theorem}[section]
\newtheorem{proposition}[theorem]{Proposition}%
\newtheorem{lemma}[theorem]{Lemma}%
\newtheorem{corollary}[theorem]{Corollary}%

\theoremstyle{remark}%
\newtheorem{example}{Example}[section]%
\newtheorem{remark}{Remark}[section]%

\theoremstyle{definition}%
\newtheorem{definition}{Definition}[section]%

\numberwithin{equation}{section}
\numberwithin{table}{section}
\numberwithin{figure}{section}

\title{Nonvanishing flats of Boolean functions and higher-order sum-freedom}

\author[1]{Christian Kaspers}
\author[1,3]{Alexandr Polujan}
\author[2]{Francisco-Javier Soto}
\author[1]{Alexander Pott}
\author[2]{Domingo Gómez-Pérez}
\author[1,2]{Vishnupriya Anupindi}

\affil[1]{Otto von Guericke University Magdeburg, Faculty of Mathematics, Institute for Algebra and Geometry, Magdeburg, Germany}
\affil[2]{Universidad de Cantabria, Santander, Spain}
\affil[3]{Ruhr University Bochum, Faculty of Computer Science, Bochum, Germany}

\date{\today}

\begin{document}

\maketitle
\begingroup
\renewcommand{\thefootnote}{}
\footnotetext{
\raggedright
\textit{Email addresses in order of authors:}\\
\href{mailto:christian.kaspers@ovgu.de}{christian.kaspers@ovgu.de} \textit{(corresponding author)},\\
\href{mailto:alexandr.polujan@rub.de}{alexandr.polujan@rub.de},
\href{mailto:fjavier.soto@unican.es}{fjavier.soto@unican.es},
\href{mailto:alexander.pott@ovgu.de}{alexander.pott@ovgu.de},
\href{mailto:domingo.gomez@unican.es}{domingo.gomez@unican.es},
\href{mailto:vishnupriya.anupindi@ovgu.de}{vishnupriya.anupindi@ovgu.de}.
}
\endgroup
\begin{abstract}

A nonvanishing $k$-flat with respect to a function $F$ from $\Fpnv$ to $\Fpmv$ is an affine $k$-dimensional subspace of $\Fpnv$ such that the sum of the images of $F$ over this subspace is nonzero. Nonvanishing flats regained lots of interest with Carlet's recent introduction of $k$th-order sum-free functions, which are functions where all $k$-flats are nonvanishing, a natural generalization of APN functions. In this paper, we show that $k$th-order sum-free functions can be distinguished by the number of nonvanishing $k$-flats of their component functions, and we use this approach to introduce a third-order sum-free function on $\Fp^7$ that is not included in the known families. This motivates us to study the number of nonvanishing $k$-flats of Boolean functions in general. There are surprisingly many results about this number hidden in the literature. We bring these results about the average degree-$k$ monomial density and the number of weight-$2^k$ codewords of certain linear codes together and give an overview in terms of nonvanishing flats. This leads, for example, to bounds on the number of nonvanishing $k$-flats of Boolean functions.
\end{abstract}


\bigskip

\section{Introduction}
\label{sec:introduction}

Recently, in \citeyear{carlet2025generalizations}, \textcite{carlet2025generalizations} introduced $k$th-order sum-free functions.

\begin{definition}
\label{def:sum-free}
    A function $F$ from $\Fpnv$ to $\Fpmv$ is \emph{$k$th-order sum-free} if for all $k$-dimensional affine subspaces $A \subseteq \Fpnv$, we have $\sum_{x\in A} F(x) \ne 0$.
\end{definition}

Sum-free functions are an extension of almost perfect nonlinear functions,  which have been introduced by \textcite{nyberg1994} in \citeyear{nyberg1994} and are among the most studied functions on finite fields. A function $F$ from $\Fpnv$ to $\Fpnv$ is \emph{almost perfect nonlinear (APN)} if the equation $F(x+a)+F(x)=b$ has at most two solutions for all nonzero $a\in \Fpnv$ and all $b\in\Fpnv$. APN functions have optimal differential properties which make them intriguing for cryptography, and they have many applications in coding and design theory. While, at first, only very few APN functions were known, by now, several infinite families, see \cite{likaleyski2024} for a list, and millions of sporadic examples~\cite{beierleetal2025preprint} of these functions have been discovered. The connection to $k$th-order sum-free functions comes from the well-known Rodier condition: a function $F$ is APN if and only if for any $2$-dimensional affine subspace $A\subseteq\Fpnv$ we have $\sum_{x\in A} F(x) \ne 0$ (for a proof see for example \cite[Lemma 1]{brinkmannleander2008}). So APN functions are precisely second-order sum-free, and it is natural to extend this concept to $k>2$. We refer to this as \emph{higher-order sum-freedom}, in contrast to the smallest nontrivial case $k=2$ and the trivial cases $k=0,1$, which reduce to the elementary conditions of having no zeros and being injective, respectively. 

Like APN functions, $k$th-order sum-free functions have interesting cryptographic properties; we refer to \textcite{carlet2025generalizations,carlet2025tDegree} for an overview. Since their introduction, they have been studied by several authors. For example \textcite{carlet2025inverse}, \textcite{cheng2026preprint}, \textcite{ebeling2024}, and \textcite{houzhao2025b,houzhao2025a} examined for which values of $k$ the inverse function $F_{inv}(x)=x^{2^n-2}$ is $k$th-order sum-free, \textcite{kaspers2026WCC} showed that there is a duality between $k$th- and $(n-k)$th-order sum-free functions of algebraic degree $k$ and $n-k$, respectively, and \textcite{heering2026preprint} demonstrated that $k$th-order sum-free functions can be used to construct good linear subcodes of the Reed-Muller code and optimal colorings of the Grassmann graph.\par

As mentioned above, there are many second-order sum-free (APN) functions and, by the duality in \cite{kaspers2026WCC}, also many $(n-2)$th-order sum-free functions. However, for $3\le k \le n-3$, $k$th-order sum-free functions seem to be rare. Until now, in this case, all known $k$th-order sum-free functions belong to the following infinite family of power functions introduced by \textcite{carlet2025generalizations,carlet2025tDegree}: the function $F_{k,j}\colon \Fpn \to \Fpn$ defined by
\begin{equation}
	\label{eq:Carlet-family}
	F_{k,j}(x) = x^\frac{2^{jk}-1}{2^j-1} = x^{1+2^j+\dots+2^{j(k-1)}}
\end{equation}
is $k$th-order sum-free if $\gcd(j,n)=1$. In particular $F_{k,1}(x) = x^{2^k-1}$ is $k$th-order sum-free in every dimension $n$. Note that for $k=2$, this family coincides with the well-known Gold APN functions, and for $k=n-1$, we obtain the inverse function up to linear equivalence.

Closely related to $k$th-order sum-free functions is the concept of (non)vanishing $k$-flats.

\begin{definition}
\label{def:vanishing}
    Let $F$ be a function from $\Fpnv$ to $\Fpmv$. A $k$-dimensional affine subspace, in brief a \emph{$k$-flat}, $A$ of $\Fpnv$ is said to be \emph{nonvanishing} with respect to $F$ if $\sum_{x \in A} F(x) \ne 0$. If this sum is 0, we call $A$ \emph{vanishing} with respect to~$F$.
\end{definition}

Using this new terminology, a function is $k$th-order sum-free if it has no vanishing $k$-flats. So the number of nonvanishing $k$-flats can be seen as a measure of how close a function is to the set of $k$th-order sum-free functions. For $k=2$, this idea is not new: motivated by the Rodier condition, \textcite{li2020} observed that the number of vanishing $2$-flats measures how far away a function is from the set of APN functions. The inverse function, for example, which is APN if $n$ is odd, has only a few vanishing $2$-flats if $n$ is even~\cite{carlet2025inverse,carlet2025generalizations}. Thus, it is close to an APN function in this regard. Furthermore, \textcite{li2020} showed a close connection between vanishing $2$-flats and the differential spectrum of functions, established relations with Steiner quadruple systems, and used vanishing $2$-flats to construct vector space partitions. Moreover, \textcite{meidlpolujanpott2023} showed that vanishing $2$-flats can be used to construct $t$-designs from certain functions.\par

Despite these interesting properties of (non)vanishing $2$-flats, so far no results on nonvanishing $k$-flats for $k \ge 3$ have been known. In this paper, we begin to fill this gap by establishing numerous results on the number of nonvanishing $k$-flats, particularly in the case of Boolean functions. Our study of Boolean functions starts with the study of sum-free functions.

Our first contribution, in \cref{sec:new_sum-free}, is the presentation of a new third-order sum-free function on $\F_2^7$ that is not contained in the Carlet family \cref{eq:Carlet-family}. To prove that the function is new, we introduce the $k$-nonvanishing spectrum as an invariant of functions under degree-$(k-1)$ equivalence, an equivalence notion that preserves $k$th-order sum-freedom. The $k$-nonvanishing spectrum contains the numbers of nonvanishing $k$-flats of the component functions of a function. In \cref{cor:spectrum_x^2^k-1_permutation}, we determine this spectrum for all sum-free functions from the Carlet family \cref{eq:Carlet-family} that are permutations. It follows from this result that our new third-order sum-free function on $\Fp^7$ is not a member of this family.\par 

Additionally, we observe that some component functions of this new function have $96\,256$ nonvanishing $3$-flats which is the maximum among $7$-variable Boolean functions of degree at most $4$ and the largest known value among all $7$-variable Boolean functions. This gives another analogy to the case $k=2$: if $F$ is a quadratic (or even more general: a plateaued) APN function and $n$ is even, then at least two thirds of its component functions are bent, and if $n$ is odd, then all its component functions are semi-bent \cite[Section~11.3.4]{carlet2021book}. We will see in \cref{sec:k=2} that bent functions are precisely those Boolean functions with the maximum number of nonvanishing $2$-flats if $n$ is even, and that semi-bent functions are those quadratic Boolean functions with the maximum number of nonvanishing $2$-flats if $n$ is odd. Therefore, together with our observations in dimension $7$, functions with a large number of nonvanishing $k$-flats are intriguing research objects, and component functions of $k$th-order sum-free functions seem to be natural candidates to study. Furthermore, these observations motivate us to study the number of nonvanishing $k$-flats of Boolean functions more generally.\par

As our second contribution, in \cref{sec:k=2,sec:add}, we present many results on the number of nonvanishing $k$-flats of Boolean functions that have been hidden in the literature. We summarize results by \textcite{salagean2023,salagean2026_bounds} about the degree-$k$ monomial density of Boolean functions and \textcite{arshad2018} about codewords of weight $4$ in certain linear codes in the language of nonvanishing $k$-flats. For example, we establish bounds on the number of nonvanishing $k$-flats in \cref{th:bounds_nonvanishing-flats}, and we determine the precise number of nonvanishing $k$-flats for certain types of Boolean functions, including monomials and direct sum functions in \cref{th:results_salagean_2}.\par

As our third contribution, in \cref{sec:computations}, we present computational results on Boolean functions with the maximum number of nonvanishing $k$-flats for $n\le 10$ and selected values of $k$. As explained above, these functions can be seen as analogues of bent functions for $k > 2$. Because of the many applications of bent functions, we expect that their analogues also give rise to intriguing new results. In this section, we also answer a question by \textcite{salagean2026_bounds} by presenting a function that achieves one of the bounds on the number of nonvanishing $k$-flats we establish in \cref{th:bounds_nonvanishing-flats}.

Before we present the details of our contributions, we introduce all the necessary definitions and basic results needed throughout the paper in \cref{sec:preliminaries}.

\section{Preliminaries}
\label{sec:preliminaries}	
Let $\F_q$ denote the finite field with $q$ elements, and let $\F_q^* = \F_q\setminus\set{0}$ denote the multiplicative group of $\F_q$. We will only consider fields of characteristic~$2$, and, throughout the paper, we will identify the finite field $\Fpn$ with the vector space $\Fpnv$. For $k\in \set{0,\dots,n}$, we denote the set of all $k$-dimensional linear subspaces of~$\Fpnv$, or \emph{$k$-subspaces} in short, by~$\U_{n,k}$ and the set of all $k$-dimensional affine subspaces of~$\Fpnv$, or \emph{$k$-flats} in short, by $\A_{n,k}$. If $n$ is clear from the context, we simply write $\U_k$ and $\A_k$, respectively. The number of $k$-subspaces of $\Fpnv$ is
\begin{equation}
	\label{eq:number_of_subspaces}
	|\U_{n,k}| = \frac{(2^{n}-1)(2^{n-1}-1) \cdots (2^{n-k+1}-1)} {(2^{k}-1)(2^{k-1}-1)\cdots(2-1)} =: \qbinom[2]{n}{k},
\end{equation}
where $\qbinom[q]{\ }{}$ denotes the $q$-binomial coefficient. For every linear subspace $U$ there are $2^{n-k}$ distinct affine cosets $a+U, a \in \Fpnv$. Thus, the number of $k$-flats of $\Fpnv$ is
\begin{equation}
	\label{eq:number_of_flats}
	|\A_{n,k}| = 2^{n-k} \qbinom[2]{n}{k}.
\end{equation}

An \emph{$n$-variable Boolean function} is a function $f\colon \Fpnv\to\Fp$, which we usually consider by its \emph{algebraic normal form (ANF)} as a multivariate polynomial
\[
    f(x_1,\dots,x_n)=\sum_{u\in\Fpnv} a_u \prod_{i=1}^{n} x_i^{u_i}, \qquad a_u\in\Fp.
\]
The set $\supp(f)=\set{x\in\Fpnv : f(x)=1}$ is the \emph{support} of $f$, and $\wt(f) = |\supp(f)|$ is the \emph{weight} of $f$.\par

We call a function $F\colon \Fpnv \to \Fpmv$ a \emph{vectorial function}. We represent it in two different ways: either in its vectorial representation in ANF, which is an $m$-dimensional vector containing the ANFs of the $n$-variable Boolean coordinate functions~$f_1,\dots,f_m$ of $F$, or if $n=m$, in its univariate representation as a polynomial $F(x) = \sum_{i=0}^{2^n-1}a_ix^i, a_i\in\Fpn$, over the finite field $\Fpn$. For a nonzero element $v\in\Fpmv$, we call the Boolean function $f_v$ defined by $f_v(x)=v\cdot F(x)$, where $\cdot$ denotes a scalar product on $\Fpmv$, a \emph{component function} of $F$. If $F$ is given in univariate representation, then the trace function $\tr\colon\Fpn\to\Fp$ defined by $\tr(x) = \sum_{i=0}^{n-1}x^{2^i}$ induces a scalar product on $\Fpn$. So $F$ has $2^m-1$ component functions, which are precisely all the linear combinations of its coordinate functions. \par

The \emph{algebraic degree} $\degalg(F)$ of a function $F\colon \Fpnv \to \Fpmv$ is the maximum degree of its coordinate functions. In univariate representation $F(x) = \sum_{i=0}^{2^n-1}a_ix^i$, we can determine the algebraic degree as the maximum $2$-weight among the exponents $i$ with $a_i \ne 0$, where the $2$-weight of an integer $i$ is the number of nonzero coefficients in its binary expansion. The algebraic degree of the zero function is $-\infty$. We call functions of algebraic degree $1$ affine, of algebraic degree $2$ quadratic, and of algebraic degree $3$ cubic. If the ANF of a function $F$ contains only terms of degree~$k$, we say that $F$ is \emph{$k$-homogeneous}.\par

From now on, let $F\colon\Fpnv\to\Fpmv$. If $S\subseteq\Fpnv$, define
\[
    \omega_F(S) := \sum_{x\in S} F(x).
\]
We call $\omega_F(S)$ the \emph{witness} of $S$ with respect to $F$. If $\mathcal{S}$ is a set of subsets of $\Fpnv$, define
\[
	N_{\mathcal{S}}(F) = \{S\in \mathcal{S} : \omega_F(S) \ne 0\}.
\]
We will usually be interested in $\mathcal{S} = \A_{n,k}$, sometimes also in $\mathcal{S} = \U_{n,k}$. Therefore, denote the number of nonvanishing $k$-flats with respect to $F$ by
\[
    \nu_{n,k}(F) = |N_{\A_{n,k}}(F)|.
\]\par
As before, we simply write $\nu_k$, if $n$ is clear from the context. In the following \cref{prop:algebraic_degree_subspace_sums}, we demonstrate a connection between $\nu_{n,k}(F)$ and the algebraic degree of $F$. To do so, we introduce the derivative of a function.\par

We define the \emph{derivative}~$D_aF \colon \Fpnv \to \Fpmv$ of $F$ in direction $a\in\Fpnv$ by $D_aF(x) = F(x) + F(x+a)$, and the $k$th-order derivative $D_{a_1}\cdots D_{a_k}F \colon \Fpnv \to \Fpmv$ of $F$ in direction $(a_1,\dots,a_k) \in(\Fpnv)^k$ by $D_{a_1}\cdots D_{a_k}F(x) = \sum_{(c_1,\dots,c_k) \in \F_2^k} F(x+ \sum_{i=1}^k c_ia_i)$. Observe that if $a\in\Fpnv$ and linearly independent $a_1,\dots,a_k \in\Fpnv$ define the $k$-flat $A = a+ \Span\set{a_1,\dots,a_k}$, then 
\begin{equation}
\label{eq:derivative_omega}
    D_{a_1}\cdots D_{a_k}F (a) = \omega_F(A).
\end{equation}
This implies that $F$ is $k$th-order sum-free if and only if its $k$th-order derivatives in linearly independent directions never take the value $0$. Furthermore, it is easy to see that $D_{a_1}\cdots D_{a_k}F$ has algebraic degree at most $\degalg(F)-k$ \cite[Proposition~5 and Corollary~1]{carlet2021book}. In particular, if $\degalg(F)<k$, then any $k$th-order derivative of $F$ is always $0$.\par

 These observations lead to several interesting consequences which are implicitly also stated in~\cite{carlet2025generalizations}. We add a proof for completeness:

\begin{proposition}
	\label{prop:algebraic_degree_subspace_sums}
	Let $F\colon \Fpnv \to \Fpmv$ and $1 \le k \le n$.
	\begin{enumerate}[label=\arabic*),itemsep=.75em]
		\item\label{item:prop1} Let $\degalg(F)<k$. Then $\omega_F(A)=0$ for all $A\in\A_{k}$, and $\nu_k(F)=0$.
		\item\label{item:prop2} Let $\degalg(F)=k$. Then
		\begin{enumerate}[label=\roman*),itemsep=.5em, topsep=.5em]
			\item\label{item:prop21} for any $U\in\U_{k}$, we have  $\omega_F(U) = \omega_F(a+U)$ for all $a \in \Fpnv$, 
			\item\label{item:prop22} $\nu_k(F)=2^{n-k}|N_{{\U_k}}(F)|$.
		\end{enumerate}
	\end{enumerate} 
\end{proposition}
\begin{proof}
	\begin{enumerate}[label=\arabic*)]
		\item The result follows from \cref{eq:derivative_omega} together with the fact stated above, that if $\degalg(F)<k$, then any $k$th-order derivative of $F$ is constant $0$.
		\item  Let $U = \Span\set{x_1,\dots,x_k}$ be a $k$-subspace of $\Fpnv$, and let $A = a+U$ for some $a\in\Fpnv$. If $a\in U$, then $A=U$. Suppose $a\notin U$, which means $A\ne U$. Then $U\cup A = \Span\set{x_1,\dots,x_k,a}$ is a $(k+1)$-subspace of $\Fpnv$. Since $\degalg(F)=k$, it follows from \ref{item:prop1} that $\omega_F(U\cup A) = \omega_F(U) + \omega_F(A) = 0$. This implies statement \ref{item:prop21}. Then \ref{item:prop22} is an immediate consequence of \ref{item:prop21} and the fact stated before \cref{eq:number_of_flats} that any $k$-subspace $U$ has $2^{n-k}$ distinct affine cosets.\qedhere
	\end{enumerate}
\end{proof}

\cref{prop:algebraic_degree_subspace_sums} immediately implies \cref{cor:degree_sum-free}:
\begin{corollary}
	\label{cor:degree_sum-free}
	Let $F \colon \Fpnv \to \Fpmv$, and let $1\le k \le n$.
	\begin{enumerate}[label=\arabic*)]
		\item\label{item:cor1} If $\degalg(F)<k$, then $F$ is not $k$th-order sum-free.
		\item\label{item:cor2} If $\degalg(F)=k$, then $F$ is $k$th-order sum-free if and only if $F$ has no vanishing $k$-subspaces, i.\,e. $|N_{\U_k}(F)|=\qbinom[2]{n}{k}$.
	\end{enumerate} 
\end{corollary}

So any $k$th-order sum-free function $F$ must have algebraic degree $r\ge k$. Moreover, proving $k$th-order sum-freedom seems to be significantly easier in the case $r=k$ since we only need to show that all linear $k$-subspaces are nonvanishing. Unsurprisingly, the $k$th-order sum-free functions from \cref{eq:Carlet-family} all have algebraic degree~$k$. So far, for $k > 2$, the only known example with $r>k$ is the inverse function~$x^{2^n-2}$: it has algebraic degree~$n-1$ and is $(n-2)$th-order sum-free if $n$ is odd \cite{carlet2025inverse}. \cref{prop:algebraic_degree_subspace_sums} also leads to \cref{cor:add_smaller_degree}.

\begin{corollary}
	\label{cor:add_smaller_degree}
	Let $1\le k \le n$, and let $F,G \colon \Fpnv\to\Fpmv$, such that $\degalg(G) < k$. Then $\nu_{n,k}(F+G) = \nu_{n,k}(F)$. In particular, if $F$ is $k$th-order sum-free, so is $F+G$.
\end{corollary}

Note the implications of the previous results: combining \cref{prop:algebraic_degree_subspace_sums,cor:add_smaller_degree} means that for a function $F$ of algebraic degree~$k$, it is sufficient to study the nonvanishing linear $k$-subspaces with respect to the $k$-homogeneous part of~$F$ to obtain results on its nonvanishing $k$-flats.

We continue with the behavior of the number of nonvanishing $k$-flats under equivalence. Two functions $F,G \colon \Fpnv\to \Fpmv$ with graphs $\mathcal{G}_F = \set{(x,F(x)) : x \in \Fpnv}$ and $\mathcal{G}_G$, respectively, are \emph{CCZ-equivalent} if there exists an affine permutation $C \colon \Fp^{n+m}\to\Fp^{n+m}$ such that
\[
\mathcal{G}_F = C (\mathcal{G}_G).
\]
The functions $F$ and $G$ are \emph{EA-equivalent} if there exists an affine permutation~$A_1$ on $\Fpnv$, an affine permutation $A_2$ on $\Fpmv$ and an affine function $A_3 \colon \Fpnv \to \Fpmv$ such that
\[
F = A_2 \circ G \circ A_1 + A_3.
\]
If $A_3 = 0$, then $F$ and $G$ are \emph{affine equivalent}, and if, in addition, $A_1,A_2$ are linear, then $F$ and $G$ are \emph{linearly equivalent.} It is well known that, in general, CCZ-equivalence is more general than EA-equivalence and EA-equivalence is more general than affine equivalence. Only in certain cases, some of the equivalence notions coincide: for example, for Boolean functions and for quadratic APN functions, CCZ-equivalence is the same as EA-equivalence. We refer to~\cite{carlet2021book} for more details on these equivalence notions.\par

\textcite{carlet2025generalizations} showed that for $k\ge 2$, in general, the number of nonvanishing $k$-flats $\nu_{n,k}(F)$ is invariant under EA-equivalence, but not under CCZ-equivalence. Note that $\nu_{n,1}(F)$ is an affine invariant. Moreover, \textcite{li2020} showed that $\nu_{n,2}(F)$ is also preserved under CCZ-equivalence (and it is well known that the APN property is CCZ-invariant). But for $k\ge 3$, this does not hold in general as the following counterexample by \textcite{carlet2025generalizations} indicates: on $\F_{2^5}$, the permutation~$x^7$ is third-order sum-free according to \cref{eq:Carlet-family} with $k=3$ and $j=1$. Its inverse~$x^9$, which is CCZ-equivalent to $x^7$, is quadratic and thus, by \cref{cor:degree_sum-free}, not third-order sum-free. Also note that in the Carlet family of $k$th-order sum-free functions from \cref{eq:Carlet-family}, the functions $F_{k,j}$ and $F_{k,n-j}$ are linearly equivalent since $F_{k,j}(x) = F_{k,n-j}(x)^{2^{j(k-1)}}$.\par 

\cref{cor:add_smaller_degree} motivates the following definition, which is a generalization of EA-equivalence that preserves the number of nonvanishing $k$-flats, see \cref{cor:sum-freedom_degree-r-invariant}.

\begin{definition}
	\label{def:degree-r-equivalent}
	Let $F,G \colon \Fpnv \to \Fpmv$ and $0\le r\le n$. The functions $F$ and $G$ are called \emph{degree-$r$ equivalent} if there exists an affine permutation $A_1$ on $\Fpnv$, an affine permutation~$A_2$ on $\Fpmv$, and a function $R \colon \Fpnv\to\Fpmv$ with $\degalg(R)\le r$ such that $F = A_2 \circ G \circ A_1 + R$.
\end{definition}

Degree-$r$ equivalence has been used in \cite{hou1996,langevinleander2008} under the name of \emph{equivalence modulo $\RM(r,n)$} to classify Boolean functions. We also remark that it has been introduced in~\cite{salagean2026_GAPN} under the name of \emph{generalized EA-equivalence (GEA-equivalence)}, and was also used without a specific name in \cite{carletfeukouasalagean2025,salagean2023,salagean2026_bounds}. We prefer the notion degree-$r$ equivalence to include the important algebraic degree of $R$ in the definition. Note that degree-$0$ equivalence is precisely affine equivalence and degree-$1$ equivalence is EA-equivalence. Furthermore, we remark that if $F$ and $G$ are Boolean functions, then the affine transformation $A_2$ can be absorbed into $R$.\par

Moreover, it is easy to see that if $F,G$ are $r$-homogeneous and degree-$(r-1)$ equivalent, we may assume that $A_1$ and $A_2$ are linear. Suppose $F,G$ are $r$-homogeneous and we have 
\[
	F = A_2 \circ G \circ A_1 + R
\] 
with $A_1(x)=Lx+a$ and $A_2(x)=Mx+b$, where $L\in \GL(n,2)$, $M\in\GL(m,2)$, $a\in\Fpnv$ and $b\in\Fpmv$, and $R\colon\Fpnv\to\Fpmv$ of algebraic degree at most $r-1$. Then
\begin{equation}
    F(x) = MG(Lx+a)+b+R(x).
\end{equation}
Adding $a$ in the input of $G$ changes the output only by terms of degree at most $r-1$. Write $G(Lx+a) = G(Lx) + Q(x)$ for some $(n,m)$-function $Q$ with $\degalg(Q) \le r-1$. Now, setting $R'(x) = MQ(x)+b+R(x)$, we have $\degalg(R') \le r-1$ and
\[
	F = M \circ G \circ L + R'.
\]
 
\cref{cor:sum-freedom_degree-r-invariant} is a direct consequence of \cref{cor:add_smaller_degree} and $\nu_{n,k}$ being EA-invariant for $k\ge 2$ and affine invariant for $k=1$.

\begin{corollary}
	\label{cor:sum-freedom_degree-r-invariant}
	Let $F\colon\Fpnv\to\Fpmv$ and $1\le k \le n$. The number of nonvanishing $k$-flats $\nu_k(F)$ is invariant under degree-$(k-1)$ equivalence. In particular, the $k$th-order sum-freedom of $F$ is a degree-$(k-1)$-invariant.
\end{corollary}

For $k>2$, this is the most general known equivalence preserving the number of nonvanishing $k$-flats of a function.

Next, we introduce the complement of a Boolean function.
\begin{definition}
    \label{def:complement_function}
    Let $I\subseteq\set{1,\dots,n}$ with $I=\set{i_1,\dots,i_d}$. Write $x_I = x_{i_1}\cdots x_{i_d}$. Let~$m$ be an $n$-variable monomial defined by $m=x_I$. We call the $n$-variable monomial~$\overline{m}$ defined by $x_{\set{1,\dots,n}\setminus I}$ the \emph{complement} of $m$. Analogously, for an $n$-variable Boolean function $f$ with terms $m_1,\dots,m_t$, so $f=m_1+\dots+m_t$, we define its \emph{complement} $\overline{f}$ by $\overline{f} = \overline{m_1}+\dots+\overline{m_t}$.
\end{definition}

Clearly, the following four properties hold: $\overline{\overline{m}} = m$ and $\overline{\overline{f}} = f$; if $m$ has degree $r$, then $\overline{m}$ has degree $n-r$; and if $f$ is $r$-homogeneous, then $\overline{f}$ is $(n-r)$-homogeneous. Moreover, \textcite{hou1996} showed that equivalence is preserved by taking the complement of two homogeneous Boolean functions:

\begin{proposition}[{\cite[Section~4]{hou1996}}]
	\label{prop:equivalence_complements}
	Let $f,g$ be $r$-homogeneous $n$-variable Boolean functions. Then $f$ and $g$ are degree-$(r-1)$ equivalent if and only if $\overline{f}$ and $\overline{g}$ are degree-$(n-r-1)$ equivalent.
\end{proposition}
More precisely, if $g = f \circ L + h$ for some $L \in \GL(n,2)$ and a Boolean function~$h$ of algebraic degree at most $r-1$, then $\overline{g} = \overline{f} \circ (L^{-1})^{T} + h'$ for a Boolean function~$h'$ of algebraic degree at most $n-r-1$. For the nontrivial proof of \cref{prop:equivalence_complements}, we refer to \textcite[Section~4]{hou1996}.\par

In \cref{sec:k=2}, linear codes, in particular Reed-Muller codes, play a significant role. A \emph{linear $[n,k,d]$ code $C$} of length~$n$ and dimension $k$ with minimum weight $d$ is a linear $k$-subspace $C \subseteq \Fpnv$ such that $d=\min\set{\wt(c) : c\in C, c\ne0}$. A matrix whose rows are a basis of $C$ is called a \emph{generator matrix} of $C$. We call the set $C^\perp = \set{x \in \Fpnv : x \cdot c = 0 \text{ for all } c\in C}$ the \emph{dual code} of $C$. Its generator matrix is called a \emph{parity check matrix} of $C$.\par

Reed-Muller codes are among the most extensively studied linear codes. The \emph{Reed-Muller code} $\RM(r,n)$ of order $r$ and length $2^n$ is the linear code consisting of the value vectors of all $n$-variable Boolean functions of algebraic degree at most $r$:
\[
    \RM(r,n) = \set{(f(x))_{x\in\Fpnv} : f \in \F_2[x_1,\dots,x_n], \degalg(f)\le r}.
\]
It has dimension $\sum_{i=0}^r\binom{n}{i}$ and minimum weight $2^{n-r}$. Moreover, $\RM(r,n)^\perp = \RM(n-r-1,n)$. We identify any codeword of $\RM(r,n)$ with its corresponding Boolean function. For a set $S \subseteq \Fpnv$, define its \emph{incidence function} $1_S \colon \Fpnv \to \F_2$ by
\[
    1_S(x) = 
    \begin{cases}
        1,&\text{if } x\in S,\\
        0,&\text{if } x\notin S.
    \end{cases}
\]
It is well-known that the minimum weight codewords of $\RM(r,n)$ are precisely the incidence functions of the $(n-r)$-flats of $\Fpnv$. For more details on Reed-Muller codes we refer to \cite{carlet2021book,macwilliamssloane1977}.\par

In \cref{sec:k=2}, we also show that for vanishing $2$-flats, the Walsh transform of a function plays an important role. The \emph{Walsh transform} of an $n$-variable Boolean function~$f$ is the function $W_f \colon \Fpnv \to \Z$ defined by $W_f(a) = \sum_{x \in \F_2^n} (-1)^{f(x) +  x\cdot a}$,	where $\cdot$ denotes a scalar product on $\Fpnv$. The values of $W_f$ are called the \emph{Walsh coefficients} of~$f$, and the multiset $\W_f = \set{W_f(a) : a \in \Fpnv}$ is the \emph{Walsh spectrum} of~$f$. The Walsh spectrum of a vectorial function $F\colon\Fpnv\to\Fpmv$ is the multiset union of the Walsh spectra of its component functions, that means $\W_F = \set{W_F(a,b): a\in \Fpnv, b \in \Fpmv \setminus\set{0}}$, where $W_F(a,b) = \sum_{x\in \Fpnv}(-1)^{a\cdot x + b\cdot F(x)}$.\par

An $n$-variable Boolean function $f$ is called \emph{$t$-plateaued} if its Walsh coefficients are in $\set{0,\pm 2^{\frac{n+t}{2}}}$. A $t$-plateaued function has $2^{n-t}$ nonzero Walsh coefficients. Note that $t$-plateauedness is invariant under EA-equivalence. Moreover, any quadratic function is $ t$-plateaued, and we can specify $t$ in this case: let $f$ be a quadratic $n$-variable Boolean function, and write $f(x)=xUx^T+\ell(x)$, where $U$ is an
upper triangular matrix over $\Fp$ and $\ell$ is affine.
Define the \emph{rank} of $f$ as $\rank(U+U^T)$ and denote it by $\rank(f)$. Since $U+U^T$ is alternating, $\rank(f)$ is even \cite[Chapter~15]{macwilliamssloane1977}. Write $r=\rank(f)$. Then $f$ is $(n-r)$-plateaued and has Walsh coefficients in $\set{0,\pm2^{n-\frac{r}{2}}}$ \cite[Chapter~5]{carlet2021book}.\par

We also introduce the \emph{nonlinearity} $\nl(F)$ of an $(n,m)$-function $F$ as $\nl(F) = 2^{n-1} - \frac{1}{2}\max_{W \in \W_F}\left|W\right|$. An $n$-variable Boolean function with maximum nonlinearity~$2^{n-1}-2^{\frac{n}{2}-1}$ is a \emph{bent function}. Bent functions are $0$-plateaued, they have Walsh coefficients $\pm 2^{\frac{n}{2}}$ and exist if and only if~$n$ is even. The simplest example of a bent function is the quadratic direct sum function $x_1x_2+\dots+x_{n-1}x_n$. An odd-dimension analogue are \emph{semi-bent functions}, which are $1$-plateaued functions with Walsh coefficients $0, \pm 2^{\frac{n+1}{2}}$. For semi-bent functions, precisely half of the Walsh coefficients are zero, while the other half are nonzero. The simplest semi-bent function is the quadratic direct sum function $x_1x_2+\dots+x_{n-2}x_{n-1}$. Contrary to the bent case, for $n$ odd and $n\ge9$ there exist functions with higher nonlinearity than semi-bent functions~\cite{kavutetal2006,kavut2010}. 

In \cref{sec:add}, we use the average degree-$k$ monomial density of Boolean functions. Let $f$ be an $n$-variable Boolean function, and denote by~$t_k$ the number of monomials of degree~$k$ that occur in the ANF of $f$ with a nonzero coefficient. \textcite[Definition~4]{salagean2023} define the \emph{degree-$k$ monomial density} $\dd_k(f)$ of $f$ as the proportion of degree-$k$ monomials occurring in the ANF of $f$ among all $\binom{n}{k}$ degree-$k$ monomials:
\begin{equation}
\label{eq:dd_definition}
    \dd_k(f) = \frac{t_k}{\binom{n}{k}}.    
\end{equation}
Then, \textcite{salagean2023} introduce the \emph{average degree-$k$ monomial density} $\add_k(f)$ of $f$ as the arithmetic mean of the monomial degree-$k$ densities of all $n$-variable Boolean functions equivalent to~$f$ under an affine input transformation:
\begin{equation}
\label{eq:add_definition}
	\add_k(f) = \frac{\sum_{g\sim f}\dd_k(g)}{|\set{g:g\sim f}|} = \frac{\sum_{M \in \GL(n,2), v\in \Fpnv} \dd_k(f\circ \varphi_{M,v})}{2^n(2^n-1)\cdots(2^n-2^{n-1})},
\end{equation}
where $g\sim f$ if $g = f \circ \varphi_{M,v}$ and $\varphi_{M,v}(x) = Mx+v$ for some $M\in\GL(n,2)$ and $v\in\Fpnv$.\par

In their work~\cite{salagean2023,salagean2026_bounds}, the authors also introduce $\dt_k(f)$ as the probability that the $k$th-order derivative $D_{a_1}\cdots D_{a_k}f(a)$ of $f$ is nonzero, where $a,a_1,\dots,a_k$ are chosen independently and uniformly at random from $\Fpnv$: 
\begin{equation}
\label{eq:dt}
	\dt_k(f) = 
	\frac{
		\left|
		\left\{
		(a,a_1,\ldots,a_k)\in(\mathbb{F}_2^n)^{k+1}
		:
		D_{a_1}\cdots D_{a_k}f(a) =1 
		\right\}
		\right|
	}{
		2^{(k+1)n}
	}.
\end{equation}
They \cite[Theorem~8]{salagean2023} demonstrate that the two notions $\add_k(f)$ and $\dt_k(f)$ are closely related and show
\begin{equation}
	\label{eq:dt_add}
	\dt_k(f) = \add_k(f)\prod_{i=n-k+1}^{n}\left(\frac{2^i-1}{2^i}\right).
\end{equation}

To conclude this section, we introduce some terms to speak about Boolean functions with the most nonvanishing $k$-flats.
\begin{definition}
\label{def:maximally_nonvanishing}
	Let $f$ be an $n$-variable Boolean function, and let $k \in \set{0,\dots,n}$. We call the function~$f$ \emph{maximally $k$-nonvanishing} if $\nu_k(f) \ge \nu_k(g)$ for any $n$-variable Boolean function~$g$. We call the function~$f$ \emph{maximally $(k,d)$-nonvanishing} if $\degalg(f)\le d$ and $\nu_k(f) \ge \nu_k(g)$ for any $n$-variable Boolean function~$g$ with $\degalg(g)\le d$.
\end{definition}
Clearly, any maximally $(k,n)$-nonvanishing function is maximally $k$-nonvanishing.

\section{The $k$-nonvanishing spectrum and a new third-order sum-free function}
\label{sec:new_sum-free}
Define a cubic function $F\colon \F_{2^7} \to \F_{2^7}$ by
\begin{equation}
\label{eq:new_sum-free_dim7}
    F(x)=x^7+x^{13}+x^{22}+x^{42}+x^{52}+x^{84}+x^{88}.
\end{equation}
Using \texttt{Magma}~\cite{magma}, we confirmed that $F$ is third-order sum-free. We are going to show that it is degree-$2$ inequivalent to the known third-order sum-free power functions $x^7$, $x^{21}$ and $x^{73}$ from \cref{eq:Carlet-family}. To do so, we introduce the  $k$-nonvanishing spectrum as a new degree-$(k-1)$ invariant of a function (see \cref{cor:sum-freedom_degree-r-invariant}).

\begin{definition}
    \label{def:spectrum}
    Let $F \colon \Fpnv \to \Fpmv$. We define the \emph{$k$-nonvanishing spectrum} of $F$ as the multiset
    \[
        \Nu_{n,k}(F) = \set{\nu_{n,k}(v\cdot F(x)) : v \in \Fpmv\setminus\set{0}}.
    \]
\end{definition}
For a multiset element $a$ with multiplicity $\ell$, we use the notation $a^{(\ell)}$. As before, we write $\Nu_k$ if $n$ is clear from the context. So $\Nu_k(F)$ is the multiset containing the numbers of nonvanishing $k$-flats of all component functions $f_v$ with $v\ne 0$ of $F$.

\begin{proposition}
\label{prop:spectrum_invariant}
    Let $F,G \colon \Fpnv \to \Fpmv$. If $F$ and $G$ are degree-$(k-1)$ equivalent, then $\Nu_k(F) = \Nu_k(G)$.
\end{proposition}
\begin{proof}
    Suppose $F$ and $G$ are degree-$(k-1)$ equivalent. By \cref{def:degree-r-equivalent}, this means there are permutations $A_1,A_2$ on $\Fpnv$ and $\Fpmv$, respectively, and a function $R\colon \Fpnv\to\Fpmv$ of algebraic degree at most $k-1$ such that $F=A_2\circ G \circ A_1 + R$. Write $A_2(x)=Mx+b$ for $M\in\GL(m,2)$ and $b\in\Fpmv$. Let $v\in \Fpmv\setminus\set{0}$, and set $w=M^Tv$. For the component functions $f_v$ of $F$ and $g_w$ of $G$, we have
    \[
        f_v(x) = v\cdot F(x) = v\cdot (MG(A_1(x))+b)+v\cdot R(x) = g_w(A_1(x))+R'(x),
    \]
    where $R'(x) = v\cdot b + v \cdot R(x)$. Hence, $f_v$ and $g_w$ are degree-$(k-1)$-equivalent, and $\nu_k(f_v) = \nu_k(g_w)$ by \cref{cor:sum-freedom_degree-r-invariant}. As $v\mapsto w=M^Tv$ is a bijection of $\Fpmv\setminus\set{0}$, the proposition follows.
\end{proof}

\begin{remark}
    Note that the converse of \cref{prop:spectrum_invariant} is not true in general. For example on $\F_{2^5}$, the third-order sum-free functions $x^7$ and $x^{15}$ share the same $3$-nonvanishing spectrum $\set{320^{(31)}}$, but they are not degree-$2$ equivalent because $x^7$ is cubic and $x^{15}$ has algebraic degree $4$.
\end{remark}

Next, we determine the $k$-nonvanishing spectrum for every $k$th-order sum-free permutation $F_{k,j}$ in the family from \cref{eq:Carlet-family}. We first determine, when $F_{k,j}$ is a permutation, before we study the nonvanishing $k$-flats of its component functions. Recall that a power function $x^d$ is a permutation on $\Fpn$ if and only if $\gcd(d,2^n-1)=1$.
\begin{proposition}
\label{prop:Carlet_permutation}
   Let $j,k,n$ be positive integers such that $j,k\le n$ and $\gcd(j,n)=1$. Define a $k$th-order sum-free function $F_{k,j}\colon \Fpn \to \Fpn$ as in \cref{eq:Carlet-family} by $F_{k,j}(x) = x^\frac{2^{jk}-1}{2^j-1}$. Then $F_{k,j}$ is a permutation if and only if $\gcd(k,n)=1$.
\end{proposition}
\begin{proof}
     If $\gcd(j,n)=1$, then $x^{\frac{1}{2^j-1}}$ is a permutation, and we have $\gcd(2^{jk}-1,2^n-1)=1$ if and only if $\gcd(k,n)=1$.
\end{proof}
We continue with a lemma about arbitrary power permutations $x^d$. 

\begin{lemma}
\label{lem:witnesses_permutation}
    Let $x^d$ be permutation on $\Fpn$. Denote $s = |N_{\U_k}(x^d)|$. Then the multiset
    \[
        \set{\omega_{x^d}(U) : U \in \U_k} = {\Fpn^*}^{\left(\frac{s}{2^n-1}\right)} \cup \set{0}^{\left(\qbinom[2]{n}{k}-s\right)}.
    \]
\end{lemma}
\begin{proof}
    Let $U \in \U_k$, and let $\alpha\in\Fpn^*$. Denote $\alpha U = \set{\alpha u : u \in U}$, and note that $\alpha U \in \U_k$. Now observe that $\sum_{x\in \alpha U}x^d = \alpha^d\sum_{x\in U}x^d$. As $\gcd(d,2^n-1)=1$, the multiset
    \[
        \set{\omega_{x^d}(\alpha U) : \alpha \in \Fpn^*} =
        \begin{cases}
            \Fpn^*,&\text{if } \omega_{x^d}(U) \ne 0,\\
            0^{(2^n-1)},&\text{if } \omega_{x^d}(U) = 0.
        \end{cases}
    \]
    Consequently, any nonzero element of $\Fpn^*$ occurs equally often as the sum of $x^d$ over a $k$-subspace $U$. The lemma follows.
\end{proof}

Note that if $x^d$ has algebraic degree $k$ and $\omega_{x^d}(U)\ne 0$ for all $k$-subspaces $U \in \U_{n,k}$, then $x^d$ is $k$th-order sum-free. If, in addition, $x^d$ is a permutation, so $\gcd(d,2^n-1)=1$, then the multiset
\[
    \set{\omega_{x^d}(A) : A \in \A_k} = {\Fpn^*}^{\left(\frac{2^{n-k}}{2^n-1}\qbinom[2]{n}{k}\right)}
\]
by \cref{lem:witnesses_permutation} with $s=\qbinom[2]{n}{k}$ and \cref{prop:algebraic_degree_subspace_sums}.

\begin{proposition}
\label{prop:Trace(ax^d)}
   Let $x^d$ be a permutation on $\Fpn$ of algebraic degree $k$, and let $\alpha\in\Fpn^*$. Define an $n$-variable Boolean function $f$ by $f(x)=\tr(\alpha x^d)$. Then
    \[
        \nu_k(f) = \frac{2^{2n-k-1}}{2^n-1}\left|N_{\U_k}(x^d)\right|.
    \]
\end{proposition}
\begin{proof}
    First, observe that $\sum_{x\in U}\tr(\alpha x^d) = \tr\left(\alpha\sum_{x\in U} x^d\right)$ because the trace function is $\F_2$-linear. In other words, $\omega_{\tr(\alpha x^d)}(U) = \tr(\alpha\omega_{x^d}(U))$. It is well known that the trace function $\tr$ is balanced, so for any $\alpha \in \Fpn^*$, there are $2^{n-1}$ values of $x\in\Fpn$ such that $\tr(\alpha x)=1$. Clearly, all of them are nonzero because $\tr(0)=0$. From \cref{lem:witnesses_permutation}, we know that every nonzero element of~$\Fpn$ occurs $|N_{\U_k}(x^d)|/(2^n-1)$ times as the witness $\omega_{x^d}(U)$ for some $U\in\U_k$. Consequently, $f$ has $\frac{2^{n-1}}{2^n-1}|N_{\U_k}(x^d)|$ nonvanishing $k$-subspaces. As $x^d$ has algebraic degree $k$, using \cref{prop:algebraic_degree_subspace_sums}, we multiply the above expression by $2^{n-k}$ to obtain the result on $\nu_k(f)$.   
\end{proof}

\cref{prop:Trace(ax^d)} now immediately gives us the $k$-nonvanishing spectrum of the $k$th-order sum-free permutations of algebraic degree $k$ included in the Carlet family \cref{eq:Carlet-family}.

\begin{corollary}
\label{cor:spectrum_x^2^k-1_permutation}
    Let $F_{k,j} \colon \Fpn \to \Fpn$ be defined by $F_{k,j}(x) = x^\frac{2^{jk}-1}{2^j-1}$. If $\gcd(k,n)=\gcd(j,n)=1$, then
    \[
        \Nu_k(F_{k,j}) = \set{\frac{2^{2n-k-1}}{2^n-1}\qbinom[2]{n}{k}^{(2^n-1)}}.
    \]
\end{corollary}

\begin{example}
    With \cref{cor:spectrum_x^2^k-1_permutation} we determine the $3$-nonvanishing spectrum of the third-order sum-free permutations $x^7, x^{21}, x^{73}$ on $\F_{2^7}$ from \cref{eq:Carlet-family} as $\set{95\,232^{(127)}}$. Using \texttt{Magma}~\cite{magma}, we computed the $3$-nonvanishing spectrum of the new function $F$ from \cref{eq:new_sum-free_dim7} as
    \begin{equation}
    \label{eq:nu_new_function}
        \Nu_3(F) = \{94\,208^{(14)},\ 95\,232^{(99)},\ 96\,256^{(14)}\}.    
    \end{equation}
    By \cref{prop:spectrum_invariant}, this implies that $F$ is not degree-2 equivalent to the third-order sum-free functions on $\F_{2^7}$ from the Carlet family \cref{eq:Carlet-family}.
\end{example}

\begin{remark}
    Note in \cref{eq:nu_new_function} that 14 component functions of the third-order sum-free function from \cref{eq:new_sum-free_dim7} have $96\,256$ nonvanishing $3$-flats. Observe in \cref{tab:dimension_5-9} in Appendix~\ref{appendix} that $7$-variable Boolean functions with $96\,256$ nonvanishing $3$-flats are maximally $(3,4)$-nonvanishing, so they have the maximum number of nonvanishing $3$-flats among $7$-variable Boolean functions of degree at most $4$. This underlines the connection between $k$th-order sum-free functions and Boolean functions with a large number of nonvanishing $k$-flats. Component functions of $k$th-order sum-free functions seem to be among those functions with the maximum number of nonvanishing $k$-flats. In \cref{tab:spectra}, we also present computational results on the $k$-nonvanishing spectra of the functions from \cref{eq:Carlet-family} for small $n$.
\end{remark}

\section{Nonvanishing $k$-flats, coding theory and the Walsh spectrum}
\label{sec:k=2}
In this section, we show that the number of nonvanishing $2$-flats of Boolean and vectorial functions is fully determined by their Walsh spectra. The results presented in this section are closely related to the work by \textcite{arshad2018}, who studied the number of codewords of weight $4$ in certain linear codes. In \cref{prop:codes_vanishing-flats}, we establish a one-to-one correspondence between such weight-$2^k$ codewords and vanishing $k$-flats.\par

Let $F \colon \Fpnv \to \Fpmv$. Denote by $H_k$ a parity-check matrix of $\RM(n-k,n)$ (or, equivalently, a generator matrix of $\RM(k-1,n)$). We define a linear code $C_{F,k}$ associated with $F$ as the code with parity-check matrix
\begin{equation}
\label{eq:C_fk}
    H_{F,k}=
    \begin{bmatrix}
        H_k\\
        F(x)
    \end{bmatrix}_{x\in\Fpnv}.
\end{equation}
We refer to \cite{heering2026preprint} for more background on $C_{F,k}$ and its connection to sum-free functions. We only introduce the following result. For simplicity, we state it in terms of vanishing $k$-flats. To obtain $\nu_k(F)$, the number of nonvanishing $k$-flats of $F$, simply subtract the number of vanishing $k$-flats of $F$ from $|\A_k|$, see \cref{eq:number_of_flats}.
\begin{theorem}
\label{prop:codes_vanishing-flats}
    Let $F\colon\Fpnv\to\Fpmv$. Any codeword of weight~$2^k$ of $C_{F,k}$ is precisely the incidence function of a vanishing $k$-flat of $F$. In particular, the number of weight-$2^k$ codewords in $C_{F,k}$ equals the number of vanishing $k$-flats of $F$, and $F$ is $k$th-order sum-free if and only if $C_{F,k}$ has no codeword of weight $2^k$.
\end{theorem}
\begin{proof}
    The Reed-Muller code $\RM(n-k,n)$ has minimum weight $2^k$ and its minimum weight codewords are precisely the incidence functions of the $k$-flats of $\Fpnv$. The code~$C_{F,k}$ is a linear subcode of $\RM(n-k,n)$ and, hence, has minimum weight at least $2^k$. Let $A\in\A_k$ be a $k$-flat of $\Fpnv$, and observe that $\omega_F(A) = \sum_{x\in A}F(x) = [F(x)]_{x\in\Fpnv}1_A$. Consequently, $1_A \in C_{F,k}$ if and only if $\omega_F(A) = 0$. So every weight-$2^k$ codeword of $C_{F,k}$ is precisely the incidence function of a vanishing $k$-flat of $F$.
\end{proof}

Using \cref{prop:codes_vanishing-flats}, we can translate a central result by \textcite{arshad2018} into the language of nonvanishing $2$-flats. In \cref{th:add} in \cref{sec:add}, we will also establish a close connection between $\nu_k(f)$ and $\add_k(f)$. We already use this result here to translate our results on $\nu_2(f)$ into results on~$\add_2(f)$.\par

Let $F\colon\Fpnv\to\Fpmv$. Define 
\begin{equation}
\label{eq:Walsh_fourth_powers}
	 Q := \sum_{W \in \W_F} W^4
\end{equation} 
as the sum of the fourth powers of the Walsh coefficients of $F$. According to \textcite[Theorem~2.5]{arshad2018}, the number of weight-$4$ codewords of $C_{F,2}$ is
\begin{equation}
	\label{eq:vanishing_2-flats_Walsh}
	\frac{1}{24} \left( \frac{1}{2^{n+m}} \left(2^{4n} + Q \right) - 3 \cdot 2^{2n} + 2^{n+1}\right),
\end{equation}
which means $F$ has precisely this number of vanishing $2$-flats. From this result, we obtain the number of nonvanishing $2$-flats of $F$: 
\begin{theorem}
	\label{th:nonvanishing_2-flats_Walsh}
	Let $F\colon\Fpnv\to\Fpmv$. Then
	\[
		\nu_2(F) = \frac{2^{4n}(2^m-1)-Q}{3\cdot2^{n+m+3}}.
	\] 
	In particular, if $f$ is an $n$-variable Boolean function, so $m=1$, then 
	\[
		\nu_2(f) = \frac{2^{4n}-Q}{3\cdot2^{n+4}} \qquad\text{and}\qquad
		\add_2(f) = \frac{2^{4n}-Q}{2^{2(n+1)}(2^n-1)(2^{n-1}-1)}.
	\]
\end{theorem}
\begin{proof}
	Subtract the number of vanishing $2$-flats with respect to $F$ in \cref{eq:vanishing_2-flats_Walsh} from $|\A_{n,2}| =\frac{2^{n-2}(2^n-1)(2^{n-1}-1)}{3}$, see \cref{eq:number_of_flats}. To obtain $\add_2(f)$, divide $\nu_2(f)$ by $|\A_{n,2}|$, see \cref{th:add}.
\end{proof}

\cref{th:nonvanishing_2-flats_Walsh} allows us to establish upper bounds for $\nu_2(f)$ and $\add_2(f)$ for a Boolean function. Furthermore, we obtain an easy proof that bent functions are maximally $2$-nonvanishing.
\begin{theorem}
	\label{th:bent_best_nonvanishing}
	Let $f$ be an $n$-variable Boolean function. We have
	\[
		\nu_2(f) \le \frac{2^{2n-4}(2^n-1)}{3} \qquad \text{and}\qquad \add_2(f) \le \frac{2^{n-2}}{2^{n-1}-1}.
	\]
	Equality holds if and only if $f$ is bent (and, thus, $n$ is even).
\end{theorem}
\begin{proof}
	To maximize $\nu_2(f)$, we need to minimize the sum $Q$ of the fourth powers of the Walsh coefficients of $f$ according to \cref{th:nonvanishing_2-flats_Walsh}. Recall that the Walsh coefficients of~$f$ satisfy Parseval's relation $\sum_{W \in \W_f}W^2 = 2^{2n}$. Thus, $Q = \sum_{W \in \W_f}W^4$ is minimal if $|W| = 2^{\frac{n}{2}}$ for all $W \in \W_f$. This is precisely the definition of a bent function, and such functions exist only if $n$ is even. The second relation follows from~\cref{th:add}.
\end{proof}

Analogously to the bent case, we also use \cref{th:nonvanishing_2-flats_Walsh} to determine $\nu_2(f)$ and $\add_2(f)$ for any $n$-variable $t$-plateaued Boolean function.
\begin{corollary}
\label{cor:plateaued}
Let $f$ be an $n$-variable $t$-plateaued Boolean function. Then
    \[
        \nu_2(f) = \frac{2^{2n+t-4}(2^{n-t}-1)}{3} \qquad \text{and}\qquad \add_2(f) = \frac{2^{n+t-2}(2^{n-t}-1)}{(2^n-1)(2^{n-1}-1)}.
    \] 
\end{corollary} 
\begin{proof}
    Recall that a $t$-plateaued function has $2^{n-t}$ nonzero Walsh coefficients~$\pm 2^{\frac{n+t}{2}}$. The result then follows from \cref{th:nonvanishing_2-flats_Walsh} and \cref{th:add}.
\end{proof}

Recall that a quadratic Boolean function of rank $r$ is $(n-r)$-plateaued. This implies the following result, which is, in terms of vanishing $2$-flats, also included in \cite[Corollary~2.12]{arshad2018}. We remark that it can also be obtained from \cite[Corollary~8]{salagean2026_bounds} with the tools we present in \cref{sec:add}.
\begin{corollary}
\label{cor:quadratic_functions_k=2}
    Let $f$ be an $n$-variable quadratic Boolean function. Denote $r=\rank(f)$. Then
    \[
        \nu_2(f) = \frac{2^{3n-r-4}(2^r-1)}{3} \qquad \text{and} \qquad \add_2(f) = \frac{2^{2n-r-2}(2^r-1)}{(2^n-1)(2^{n-1}-1)}.
    \]
\end{corollary}
This result leads to a bound on the number of nonvanishing $2$-flats of a quadratic $n$-variable Boolean function if $n$ is odd that is tight for semi-bent functions.
\begin{corollary}
\label{cor:semi-bent}
    Let $n$ be odd, and let $f$ be an $n$-variable quadratic Boolean function. Then
    \[
        \nu_2(f) \le \frac{2^{2n-3}(2^{n-1}-1)}{3} \qquad\text{and}\qquad \add_2(f) \le \frac{2^{n-1}}{2^n-1}.
    \]
    Equality holds if and only if $f$ is semi-bent.
\end{corollary}
\begin{proof}
    Semi-bent functions have rank $n-1$, which is the maximum rank if $n$ is odd. The result then follows from \cref{cor:quadratic_functions_k=2}.
\end{proof}

\begin{remark}
\label{rem:k=2_summary}
We summarize our observations for Boolean functions and $k=2$. If $n$ is even, then bent functions are maximally $2$-nonvanishing and are optimal in the sense that they attain the upper bound from \cref{th:bent_best_nonvanishing}. Things become more complicated if $n$ is odd, though. In this case, the upper bound in \cref{th:bent_best_nonvanishing} cannot be attained, but, according to \cref{cor:semi-bent}, quadratic semi-bent functions are maximally $(2,2)$-nonvanishing. However, the question which functions are maximally $2$-nonvanishing if $n$ is odd is still open. Computational results in \cref{sec:computations} show that for $n \in\set{5,7,9}$, there are nonquadratic functions with more nonvanishing $2$-flats than semi-bent functions. 
\end{remark}

\section{Nonvanishing $k$-flats and the average degree-$k$ monomial density}
\label{sec:add}
In this section, we demonstrate the connection between the work by \textcite{salagean2023,salagean2026_bounds} and the number of nonvanishing $k$-flats of Boolean functions. This allows us to translate several of their results into the language of nonvanishing flats. Recall the definition of the degree-$k$ monomial density $\dd_k(f)$ and the average degree-$k$ monomial density $\add_k(f)$ of a Boolean function $f$ from \cref{eq:dd_definition,eq:add_definition}, respectively.\par

In \cref{th:add}, we show the relation between $\add_k(f)$ and $\nu_k(f)$, the number of nonvanishing $k$-flats of $f$. Intuitively, this connection comes from the following observation, which is in a similar way also observed in \cite[Section 2]{salagean2023}. We add a short proof: 
\begin{lemma}
\label{lem:standard_subspaces}
    Let $f$ be an $n$-variable Boolean function, and let $E=\Span\set{e_{i_1},\dots,e_{i_k}}$ be a $k$-subspace of $\Fpnv$ spanned by $k$ distinct standard basis vectors $e_{i_1},\dots,e_{i_k}$ of $\Fpnv$. Then $\omega_f(E) = 1$ if and only if the monomial $x_{i_1}\cdots x_{i_k}$ occurs in the ANF of $f$.
\end{lemma}
\begin{proof}
    Observe that $\omega_f(E)=1$ if and only if $E$ is nonvanishing with respect to an odd number of monomials in the ANF of $f$. Let $m$ be an $n$-variable monomial of degree $d$. If $d<k$, we have $\omega_m(E) = 0$ by \cref{prop:algebraic_degree_subspace_sums}. Now, note that for any $v\in E$, we have $\wt(v)\le k$, and $\wt(v)=k$ if and only if $v=\sum_{j=1}^k e_{i_j}$. Consequently, if $d>k$, we also have $\omega_m(E)=0$. Finally, if $d=k$, then it is easy to see that $\omega_{m}(E)=1$ if and only if $m = x_{i_1}\cdots x_{i_k}$.
\end{proof}

Thanks to \cref{lem:standard_subspaces}, we can determine $t_k$, the number of degree-$k$ monomials in the ANF of $f$, by determining $\omega_f(E) = D_{e_{i_1}}\cdots D_{e_{i_k}}f(0)$ for any $k$-subspace $E$ spanned by $k$ distinct standard basis vectors $e_{i_1},\dots,e_{i_k} \in \Fpnv$. In the definition of $\add_k(f)$, we now consider all affine transformations $f\circ \varphi_{M,v}$ of $f$. Observe that we can also apply this affine transformation to the subspace $E$ instead, so $\omega_{f\circ \varphi_{M,v}}(E) = \omega_f(A)$, where $A = v + \Span\set{Me_{i_1},\dots,Me_{i_k}}$, which means $A$ is spanned by the columns $i_1,\dots,i_k$ of $M$ and shifted by $v$ \cite[Lemma~7]{salagean2023}. Consequently, to determine $\add_k(f)$, we need to take into account $\omega_f(A)$ for any affine $k$-flat $A\subseteq\Fpnv$. For more details, we refer to \cite[Theorem~8]{salagean2023}.

\begin{theorem}
	\label{th:add}
	Let $f$ be an $n$-variable Boolean function. For $0\le k \le n$, we have
	\begin{equation}
	\label{eq:add}
		\add_k(f) =\frac{\nu_k(f)}{2^{n-k}\qbinom[2]{n}{k}}.
	\end{equation}
\end{theorem}
\begin{proof}
	Denote $B_k = \set{(a,a_1,\dots,a_k) \in(\Fpnv)^{k+1} : a_1,\dots,a_k \text{ are linearly independent}}$. In \cite[Theorem~8]{salagean2023}, the authors show that
	\begin{equation}
		\label{eq:add2}
		\add_k(f) = \frac{\left| \set{(a,a_1,\dots,a_k)\in B_k : D_{a_1}\cdots D_{a_k}f(a)=1}\right|}{|B_k|}.
	\end{equation}
	Note that every $k$-flat $A$ of $\Fpnv$ can be represented in $2^k|\GL(k,2)|$ ways: we have $2^k$ possible choices for $a$ and $|\GL(k,2)|$ choices for a basis of the underlying linear subspace. Setting $J := 2^k|\GL(k,2)|$ and recalling the number of affine $k$-flats of $\Fpnv$ from \cref{eq:number_of_flats}, we rewrite \cref{eq:add2} as
	\[
	\add_k(f)=\frac{J\cdot\nu_k(f)}{J\cdot 2^{n-k}\qbinom[2]{n}{k}}.
	\]
	The theorem follows.
\end{proof}

Note that we can rewrite \cref{eq:add} with the help of \cref{eq:number_of_flats} as
\[
		\add_k(f) =\frac{\nu_k(f)}{|\A_k|}.
\]
Thus, for a Boolean function $f$, the average degree-$k$ monomial density $\add_k(f)$ equals precisely the proportion of nonvanishing $k$-flats with respect to $f$ among all $k$-flats of $\Fpnv$. If $f$ has algebraic degree $k$, we can simplify \cref{th:add} using \cref{prop:algebraic_degree_subspace_sums}:

\begin{corollary}
	\label{cor:add_homogeneous}
	Let $f$ be an $n$-variable Boolean function of algebraic degree $k$. Then
	\[
		\add_k(f) = \frac{|N_{\U_k}(f)|}{\qbinom[2]{n}{k}}.
	\]
\end{corollary}

Note that it follows from \cref{prop:algebraic_degree_subspace_sums} that $\add_k(f) = 0$ if $\degalg(f)<k$, and from \cref{cor:sum-freedom_degree-r-invariant} that $\add_k(f)$ is invariant under degree-$(k-1)$ equivalence if $k\ge 1$. This was also shown in~\cite[Corollary~9]{salagean2023}.\par

Furthermore, we can also obtain a direct connection between $\nu_k(f)$ and $\dt_k(f)$. To simplify the expression, let from now on
\begin{equation}
\label{eq:gamma}
	\gamma_k=2^\frac{(k+1)k}{2}\prod_{i=1}^{k}(2^i-1).
\end{equation}

\begin{proposition}
\label{prop:N_Ak-dt_k}
	Let $f$ be an $n$-variable Boolean function. Then
	\[
		\dt_k(f) = \frac{\gamma_k\nu_k(f)}{2^{(k+1)n}}.
	\]
\end{proposition}
\begin{proof}
	Plug $\add_k(f)$ from \cref{eq:add} into the formula for $\dt_k(f)$ from \cref{eq:dt_add}. Use the expression for the $2$-binomial coefficient from \cref{eq:number_of_subspaces} and simplify.
\end{proof}

In both of their works, S\u{a}l\u{a}gean and Reyes-Paredes determine $\add_k(f)$ or $\dt_k(f)$ for various Boolean functions \cite[Proposition~10, Corollary~12]{salagean2023},\cite[Corollaries~5--8]{salagean2026_bounds}. We translate their most important results into the language of nonvanishing $k$-flats using \cref{th:add,prop:N_Ak-dt_k} and summarize them in \cref{prop:results_salagean_1,th:results_salagean_2}. In \cref{prop:results_salagean_1}, we use the convention $\nu_{n,k}(f) = 0$ for $k>n$.

\begin{proposition}
\label{prop:results_salagean_1} Let $f$ be an $n$-variable Boolean function, and let $g$ be an $m$-variable Boolean function. Define an $(n+m)$-variable Boolean function $h$ by $h(x_1,\dots,x_{n+m})=f(x_1,\dots,x_n) + g(x_{n+1},\dots,x_{n+m})$. Then 
		\[
			\nu_{n+m,k}(h) = 2^{(k+1)m}\nu_{n,k}(f) + 2^{(k+1)n}\nu_{m,k}(g) - 2\gamma_k \nu_{n,k}(f)\nu_{m,k}(g).
		\]
	In particular, if $m=1$ and $g(x_{n+1})=0$, i.\,e. $h(x_1,\dots,x_{n+1}) = f(x_1,\dots,x_n)$, then
        \[
		\nu_{n+1,k}(h) = 2^{k+1}\nu_{n,k}(f).
		\] 
\end{proposition}
\begin{proof}
	The results follow from using \cref{prop:N_Ak-dt_k} to transform the results about $\dt_k(f)$ from \cite[Proposition~10]{salagean2023} into results about $\nu_k$.
\end{proof}

In \cref{th:results_salagean_2}, we determine the number of nonvanishing $k$-flats of monomials and direct sum functions. We remark that the results in \cite[Corollaries~5 and~6]{salagean2026_bounds} more generally cover Boolean functions that are sums of functions with disjoint sets of variables, of which direct sum functions are a special case. We leave it to the reader to combine these results with \cref{th:add} to obtain results about $\nu_k(f)$ for these more general functions.
\begin{theorem}
	\label{th:results_salagean_2}
	\begin{enumerate}[label=\arabic*),itemsep=6pt]
		\item Let $m$ be an $n$-variable monomial of degree $d$. Then
		\[
			\nu_k(m) = 2^{(n-d)(k+1)}\qbinom[2]{d}{k}.
		\]
		\item Let $t,d,n$ be positive integers such that $td\le n$. Define an $n$-variable Boolean function $f$ by $f(x_1,\dots,x_n) = x_1\cdots x_d + x_{d+1} \cdots x_{2d} + \dots + x_{(t-1)d+1} \cdots x_{td}$. Then
		\[
		\nu_k(f) = \sum_{i=1}^{t} \binom{t}{i} (-2\gamma_k)^{i-1} \qbinom[2]{d}{k}^i 2^{(k+1)(n-id)}.
		\]
	\end{enumerate}
\end{theorem}
\begin{proof}
	The results follow from \cite[Proposition~4 and Corollary~7]{salagean2026_bounds} together with \cref{prop:N_Ak-dt_k}.
\end{proof}

Additionally, \textcite[Proposition~11]{salagean2023} present a useful result about complement functions (see \cref{def:complement_function}): they show that for an $n$-variable $k$-homogeneous Boolean function $f$ with complement $\overline{f}$, we have $\add_k(f) = \add_{n-k}(\overline{f})$. Using \cref{th:add}, we restate this result in terms of the number of nonvanishing $k$-flats.
\begin{proposition}
\label{prop:complement_nonvanishing}
    Let $f$ be an $n$-variable $k$-homogeneous Boolean function, and denote its complement by $\overline{f}$. Then
    \[
        \nu_{n-k}(\overline{f}) = 2^{2k-n} \nu_k(f).
    \]
\end{proposition}
\cref{prop:complement_nonvanishing} implies the following:
\begin{corollary}
\label{cor:complement_maximally}
    Let $f$ be a $k$-homogeneous $n$-variable Boolean function. If $f$ is maximally $(k,k)$-nonvanishing, then $\overline{f}$ is maximally $(n-k,n-k)$-nonvanishing.
\end{corollary}

\begin{remark}
\label{rem:complement}
    Note that, in general, \cref{cor:complement_maximally} does not hold for maximally $k$-nonvanishing functions because they can have degree greater than $k$. One counterexample: in dimension~$5$, the function $x_1x_2x_3+x_1x_4x_5$ is maximally $3$-nonvanishing, but its complement $x_4x_5+x_2x_3$ is not maximally $2$-nonvanishing because there is a function of degree $4$ with more nonvanishing $2$-flats, see \cref{tab:k=2} in Appendix~\labelcref{appendix} ($x_4x_5+x_2x_3$ is semi-bent and maximally $(2,2)$-nonvanishing, though).
\end{remark}    

\textcite[Theorem~9 and Corollary~10]{salagean2026_bounds} also establish bounds on $\dt_k(f)$ and $\add_k(f)$. In \cref{th:bounds_nonvanishing-flats}, we translate their results with the help of \cref{th:add} into bounds on the number of nonvanishing $k$-flats. Observe that \labelcref{item:bound23} is already included in \cref{th:bent_best_nonvanishing}. 

\begin{theorem}
	\label{th:bounds_nonvanishing-flats}
	Let $f$ be an $n$-variable Boolean function of algebraic degree $d$. For any~$k \in \set{1,\dots,d}$, we have
	\begin{equation}
	\label{eq:bound_nonvanishing}
		2^{(n-d)(k+1)} \qbinom[2]{d}{k} \le \nu_k(f) \le \frac{2^{2(n-k)}}{2^{n-k+1}-1}\qbinom[2]{n}{k}.
	\end{equation}
    Moreover:
    \begin{enumerate}[label=\arabic*),topsep=0pt]
		\item\label{item:bound21} The lower bound is tight if $f$ is degree-$(k-1)$ equivalent to the monomial $x_1\cdots x_d$.
		\item\label{item:bound22} For $k=1$, the upper bound is tight if and only if $f$ is balanced.
		\item\label{item:bound23} For $k=2$, the upper bound is tight if and only if $f$ is bent (and thus, $n$ is even).
		\item\label{item:bound25} If $k=d \ge 2$ and $n-k$ is odd, then the following improved upper bound holds:
		\begin{equation}
	       \label{eq:bound_nonvanishing_special}
		      \nu_k(f) \le \frac{2^{2(n-k)+1}}{2^{n-k+2}-1}\qbinom[2]{n}{k}.
	       \end{equation}
	\end{enumerate}
\end{theorem}

\begin{remark}\label{rem:bounds}
    \textcite[Remark~1]{salagean2026_bounds} remark that an $n$-variable Boolean function $f$ attains the upper bound in \cref{eq:bound_nonvanishing} if and only if $D_{a_1}\cdots D_{a_{k-1}}f$ is balanced in any linearly independent direction $(a_1,\dots,a_{k-1})\in(\Fpnv)^{k-1}$. In our language, this means the following. Let $U\in\U_{k-1}$ defined by $U=\Span\set{a_1,\dots,a_{k-1}}$, and let $A=a+U$ for some $a\in\Fpnv$. Recall from \cref{eq:derivative_omega} that $\omega_f(A) = D_{a_1}\cdots D_{a_{k-1}}f(a)$. Therefore, $f$ attains the upper bound in \cref{eq:bound_nonvanishing} if and only if for every subspace $U\in\U_{k-1}$, exactly half of its $2^{n-k+1}$ affine cosets $a+U$ are nonvanishing with respect to $f$.
\end{remark}

In \cref{prop:easy_k}, we add a few more results about $\nu_k(f)$ for $k\le 2$ and $k\ge n-2$. We remark that \textcite[Corollary~10]{salagean2026_bounds} also show \labelcref{item:bounddk1} and \labelcref{item:bounddkn}, and implicitly state \labelcref{item:bounddk2} in terms of $\add_k(f)$. Recall that we can obtain $\add_k(f)$ from $\nu_k(f)$ using \cref{eq:add}, so all the following results can be translated into results on $\add_k(f)$.
\begin{proposition}
\label{prop:easy_k}
    Let $f$ be an $n$-variable Boolean function of algebraic degree $d$. The following holds for $\nu_k(f)$:
    \begin{enumerate}[label=\arabic*),topsep=6pt]
        \item\label{item:bounddk0} If $k=0$, then
        \[
            \nu_0(f) = \wt(f).
        \]
        \item\label{item:bounddk1} If $k=1$, then
        \[
            \nu_1(f) = \wt(f)(2^n-\wt(f)).
        \]
        \item\label{item:bounddk2} If $d=k=2$ and $n$ is odd, then the upper bound from \cref{eq:bound_nonvanishing_special} is tight if and only if $f$ is semi-bent.
        \item\label{item:bounddkn-2} If $d=k=n-2$, then
        \[
            \nu_{n-2}(f) \le
            \begin{cases}
                \frac{2^n(2^n-1)}{3}&\text{if } $n$ \text{ is even},\\[.5em]
                \frac{2^n(2^n-2)}{3}&\text{if } $n$ \text{ is odd}.
            \end{cases}
        \]
        If $n$ is even (odd), equality holds if and only if $f$ is degree-$(n-3)$ equivalent to a $(n-2)$-homogeneous function $g$ such that $\overline{g}$ is bent (semi-bent).
        \item\label{item:bounddkn-1} If $k=n-1$, then
        \[
            \nu_{n-1}(f) = 
            \begin{cases}
                2^n &\text{if } d=n-1,\\
                2^n-1 &\text{if } d=n.
            \end{cases}
        \]
        \item\label{item:bounddkn} If $d=k=n$, then
        \[
            \nu_n(f) = 1.
        \]
    \end{enumerate}
\end{proposition}
\begin{proof}
    \begin{enumerate}[label=\arabic*),topsep=3pt]
        \item For any $x\in\Fpnv$, the $0$-flat $\set{x}$ is nonvanishing if and only if $f(x)=1$.
        \item The result follows from \cite[Proposition~3]{salagean2026_bounds} together with \cref{prop:N_Ak-dt_k}.
        \item See \cref{cor:semi-bent}.
        \item Recall from \cref{cor:add_smaller_degree} that we can assume without loss of generality that $f$ is $(n-2)$-homogeneous. The result then follows from \cref{th:bent_best_nonvanishing,cor:quadratic_functions_k=2,cor:semi-bent} together with \cref{prop:complement_nonvanishing}.
        \item For $d=n-1$, assume analogously to the proof of \labelcref{item:bounddkn-2} that $f$ is $(n-1)$-homogeneous. Then $\overline{f}$ is linear and, thus, balanced. By \labelcref{item:bounddk1}, we have $\nu_1(\overline{f}) = 2^{2n-2}$. Using \cref{prop:complement_nonvanishing} and \cref{cor:add_smaller_degree} yields the result. For $d=n$, observe that there are $2(2^n-1)$ hyperplanes, which we can see as $2^n-1$ pairs of hyperplanes $H$ and $H'$, each of which partitions $\Fpnv$. As $f$ has degree $n$, we have $\omega_{f}(\Fpnv)=\omega_f(H)+\omega_{f}(H')=1$ for each hyperplane pair $H,H'$. Consequently, $\omega_f(H)\ne\omega_f(H')$, which means $\omega_f(H)=1$ for $2^n-1$ hyperplanes $H$.
        \item There is only one $n$-flat, namely $\Fpnv$ itself, and, up to degree-$(n-1)$ equivalence, there is only one function of degree $n$, namely $x_1\cdots x_n$. This function takes the value $1$ at precisely one point. \qedhere 
    \end{enumerate}
\end{proof}

\begin{remark}
\label{rem:tight_bounds}
    Except for the trivial cases $k\in\set{1,n}$ and the bent case $k=2$ and $n$ even, it is unknown if there exist functions attaining the upper bound in \cref{eq:bound_nonvanishing}. It follows from \cref{prop:easy_k} that there are no such functions if $k=n-1$. Computational results in small dimensions hint that there may not be any. Regarding the improved bound from~\cref{eq:bound_nonvanishing_special}, however, we found a cubic $6$-variable function attaining this bound if $k=3$. This is the first example of a function attaining this bound, except for quadratic semi-bent functions and $k=2$. For more details, see \cref{sec:computations}.
\end{remark}

\cref{prop:easy_k} immediately gives some results on maximally $k$-nonvanishing functions.
\begin{corollary}
\label{cor:easy_k-maximally}
    In the following cases, an $n$-variable Boolean function $f$ is maximally $k$-nonvanishing:
    \begin{enumerate}[label=\arabic*)]
        \item for $k=0$ if and only if $f$ has no zero. In this case, $\nu_0(f)=2^n$. 
        \item for $k=1$ if and only if $f$ is balanced. In this case, $\nu_1(f)=2^{2n-2}$. 
        \item for $k=2$ if and only if $f$ is bent. In this case, $\nu_2(f)=\frac{2^{2n-4}(2^n-1)}{3}$. 
        \item for $k=n-1$ if and only if $f$ has degree $n-1$. In this case, $\nu_{n-1}(f)=2^n$.
        \item for $k=n$ if and only if $f$ has degree $n$. In this case, $\nu_n(f)=1$.
    \end{enumerate}
\end{corollary}

\section{Computational results on the maximum number of nonvanishing $k$-flats of Boolean functions for small $n$}
\label{sec:computations}

In this section, we present observations on maximally $k$-nonvanishing and maximally $(k,d)$-nonvanishing Boolean functions for $n\le 10$ and certain values of $k$ with $2\le k\le n-2$ based on the known classifications of Boolean functions. The supporting tables can be found in Appendix~\labelcref{appendix}.

We begin with $k=2$. Recall that bent functions are maximally $2$-nonvanishing but exist only if $n$ is even, whereas quadratic semi-bent functions are maximally $(2,2)$-nonvanishing if $n$ is odd. However, both types of functions are optimal as they attain the bounds in \cref{eq:bound_nonvanishing} and \cref{eq:bound_nonvanishing_special}, respectively. Thus, the remaining open question is: what is the maximum number of nonvanishing $2$-flats of a Boolean function $f$ of arbitrary degree if $n$ is odd? A natural starting point to answering this question are functions with nonlinearity at least $2^{n-1}-2^{\frac{n-1}{2}}$, which is the nonlinearity of a semi-bent function. For $n\in\set{3,5,7}$, this is the optimal nonlinearity of a Boolean function, for $n\ge 9$, there are functions with greater nonlinearity~\cite{kavutetal2006,kavut2010}. Recall that the nonlinearity of a function depends on its maximum Walsh coefficient, while the number of its nonvanishing $2$-flats depends on the sum of the fourth powers of its Walsh coefficients. So functions with large nonlinearity are promising candidates to have many nonvanishing $k$-flats.\par

\textcite{arshad2018} showed that for $n = 9$, there are functions with more nonvanishing $2$-flats than semi-bent functions. His computations demonstrate that the functions from \cite{kavutetal2006}, which have higher nonlinearity (241) than semi-bent functions~(240), also have more nonvanishing $2$-flats. We improve upon these results by computationally confirming that the functions of nonlinearity~242 from \cite{kavut2010} have even more nonvanishing $2$-flats than those from \cite{kavutetal2006}. Furthermore, we verify that functions with the same nonlinearity as semi-bent functions can also have more nonvanishing $2$-flats. This is the case for the functions with five-valued Walsh spectrum from \cite[Theorems~7 and 9]{maitra2002} in dimensions 5, 7, and 9. Since $5$-variable Boolean functions are fully classified up to affine equivalence \cite{langevin2009,maiorana1991}, we confirm that for $n=5$, the function from \cite{maitra2002} is actually maximally $2$-nonvanishing. We summarize our computations including the precise numbers of nonvanishing $2$-flats of the functions mentioned in this paragraph in \cref{tab:k=2}.

We now consider $k\ge 3$. Thanks to the complete classification of Boolean functions for $n \le 6$ in \cite{langevin2009,maiorana1991} mentioned above, we can computationally determine all maximally $k$-nonvanishing functions for all values of $k$ in these dimensions. For $n=6$ and $k=3$, hence $n-k$ is odd, the following observation is particularly interesting: the maximally $3$-nonvanishing function $f$ defined by
\begin{equation*}
\label{eq:n=6_k=3}
     f(x_1,\dots, x_6) = x_1x_3x_5+x_1x_4x_6+x_2x_3x_5+x_2x_3x_6+x_2x_4x_5
\end{equation*}
is cubic and has $\nu_3(f)=5\,760$ nonvanishing $3$-flats, which means it attains the upper bound from~\cref{eq:bound_nonvanishing_special}. This answers a question by \textcite[Remark~1]{salagean2026_bounds}, who asked if for $n-k$ odd and $k=d>2$, there are functions attaining this upper bound. For $n=7$, we can also determine the maximally $k$-nonvanishing functions for $k\in\set{4,5}$ thanks to the classification in \cite{gillotlangevin2023}. \par 

Finally, for $7\le n \le 10$, we are able to give results on maximally $(k,d)$-nonvanishing functions of certain degrees $d$ in \cref{tab:dimension_5-9,tab:dimension_10}. The values of $d$ correspond to the partial classification of $n$-variable Boolean functions for $n\ge 7$ up to degree-$r$ equivalence for functions of degree $d$ and certain values of $r$ from \cite{brierlangevin2003,gillotlangevin2023,khoruzhii2026,langevin2018,langevinleander2008}. We summarize these results in \cref{tab:dimension_5-9,tab:dimension_10}.

\begin{remark}
    We know from \cref{cor:complement_maximally} that the complement of any $k$-homogeneous maximally $(k,k)$-nonvanishing function is maximally $(n-k,n-k)$-nonvanishing. For $k=n-2$, we confirm in \cref{tab:dimension_5-9} that the complement of a quadratic bent function for $n=6$ and the complement of a quadratic semi-bent function for $n=7$ are also maximally $(n-2)$-nonvanishing. For $3\le k \le n-3$, we also observe \cref{cor:complement_maximally} twice in \cref{tab:dimension_5-9}: for $n=7$ and $k=3,4$, and for $n=8$ and $k=3,5$. For $n=7$, we confirm that the maximally $(4,4)$-nonvanishing function is also maximally $4$-nonvanishing. However, we cannot confirm this for the maximally $(3,4)$-nonvanishing function because only $7$-variable functions of degree at most 4 have been classified up to degree-$2$ equivalence. So there may be functions of degree at least 5 with more nonvanishing $3$-flats than our example. The same holds in dimension $8$. \par 
\end{remark}

In general, the question of finding maximally $k$-nonvanishing functions for $3\le k \le n-2$ remains open. The search for functions of high nonlinearity, i.\,e., the case $n$ odd and $k=2$, shows that it may be difficult to answer.\par

In \cref{tab:spectra}, we conclude with computational data on the $k$-nonvanishing spectra of functions from the Carlet family~\cref{eq:Carlet-family}. Recall that we determined the spectrum of permutations in this family in \cref{cor:spectrum_x^2^k-1_permutation}, where it is single-valued. From \cref{tab:spectra}, we see that several functions from \cref{eq:Carlet-family} have maximally $k$-nonvanishing component functions.

\section{Conclusion and open problems}
In this paper, we provided an extended overview of nonvanishing $k$-flats of Boolean functions. We demonstrated their connections to other concepts, such as $k$th-order sum-free functions, linear codes and the average degree-$k$ monomial density. Furthermore, we introduced the notions of maximally-$k$ and maximally $(k,d)$-nonvanishing functions to characterize Boolean functions with the maximum number of nonvanishing $k$-flats. We also established bounds on this number and presented functions with a large number of nonvanishing $k$-flats in small dimensions based on computational experiments.\par

Based on these results and observations, we believe that addressing the following questions will help further develop the theory of nonvanishing $k$-flats:

\begin{enumerate}[label=\arabic*)]
    \item The newly found third-order sum-free function in dimension $7$ we presented in \cref{eq:new_sum-free_dim7} has several cubic components which are maximally $(3,4)$-nonvanishing, see \cref{eq:nu_new_function}. Under which conditions does a $k$th-order sum-free function have maximally $k$- or $(k,d)$-nonvanishing functions among its component functions? 
    
    \item As indicated in \cref{sec:computations}, even in small dimensions, there are several open cases in which the maximally $k$-nonvanishing $n$-variable Boolean functions are not known. We believe it is an interesting problem to identify such Boolean functions in small dimensions and to understand further differences and similarities to bent functions.
    
    \item The cubic $6$-variable Boolean function in \cref{eq:n=6_k=3} attains the theoretical bound on the number of nonvanishing $3$-flats we established in \cref{eq:bound_nonvanishing_special}. This is the first such function for $k>2$. Are there more functions other than (semi-)bent functions and the newly found example for $n=6$ that attain the bounds from \cref{th:bounds_nonvanishing-flats}?
    
    \item Is there another infinite family of maximally $k$-nonvanishing functions for $3\le k \le n-2$ besides bent functions (which correspond to $k=2$ and present the only nontrivial example)?
\end{enumerate}

\section*{Acknowledgments}
Parts of this work have been presented at the Fourteenth International Workshop on Coding and Cryptography (WCC 2026, Paris), at the 11th International Workshop on Boolean Functions and their Applications (BFA 2026, Bergen), and at the conference Finite Geometry, Combinatorics, Boolean Functions and their Links (2026, Magdeburg). Some results presented in this article were obtained when Alexandr Polujan visited Vishnupriya Anupindi and Domingo Gómez-Pérez at the University of Cantabria in late January 2026. He would like to thank the hosts and the institution for their hospitality and excellent working conditions.

Christian Kaspers, Alexander Pott and Vishnupriya Anupindi were funded by the Deutsche Forschungsgemeinschaft (DFG, German Research Foundation)~--- 541511634 ``AEI-DFG: Boolean Functions meet Combinatorics (BONITO)''. Alexandr Polujan is also funded by DFG~--- 581467925 ``Combinatorial Problems from Symmetric Cryptography''. Francisco-Javier Soto and Domingo Gómez-Pérez were supported in part by grant PCI2024-155063-2 (BONITO, Boolean Functions Meet Combinatorics), funded by MICIU/AEI/10.13039/501100011033. 

\section*{Declaration of AI use}
The majority of this paper was developed and written without the use of generative AI. We used generative AI to find the third-order sum-free function on~$\Fp^7$ in \cref{eq:new_sum-free_dim7} outside the Carlet family~\cref{eq:Carlet-family}. We also used generative AI to translate results from $\add_k(f)$ language into $\nu_k(f)$ language in \cref{prop:N_Ak-dt_k,prop:results_salagean_1,th:results_salagean_2}; however, we discovered the connection between these concepts without AI. Besides this, we used AI for finding typos and cleaning up notational issues.

\printbibliography

@phdthesis{arshad2018,
	title = {Contributions to the theory of almost perfect nonlinear functions},
	author = {Arshad, Razi},
	year = {2018},
	type={{PhD} thesis},
	address={Magdeburg},
	school={Otto von Guericke University},
	url = {http://dx.doi.org/10.25673/13406},
	urn = {urn:nbn:de:gbv:ma9:1-1981185920-134691},
	doi = {10.25673/13406}
}

@misc{beierleetal2025preprint,
	title={Millions of inequivalent quadratic {APN} functions in eight variables}, 
	author={Christof Beierle and Philippe Langevin and Gregor Leander and Alexandr Polujan and Shahram Rasoolzadeh},
	year={2025},
	eprint={2508.04644},
	archivePrefix={arXiv},
	primaryClass={math.CO},
	url={https://arxiv.org/abs/2508.04644}, 
}

@inproceedings{brierlangevin2003,
	title     = {Classification of {B}oolean Cubic Forms in Nine Variables},
	author    = {Eric Brier and Philippe Langevin},
	booktitle = {Proceedings 2003 IEEE Information Theory Workshop (Cat. No.03EX674)},
	pages     = {179--182},
	year      = {2003},
	publisher = {IEEE Press},
	address = {Piscataway},
	doi = {10.1109/ITW.2003.1216724},
}

@article {brinkmannleander2008,
	AUTHOR = {Brinkmann, Marcus and Leander, Gregor},
	TITLE = {On the classification of {APN} functions up to dimension five},
	JOURNAL = {Des. Codes Cryptogr.},
	FJOURNAL = {Designs, Codes and Cryptography. An International Journal},
	VOLUME = {49},
	YEAR = {2008},
	NUMBER = {1-3},
	PAGES = {273--288},
	ISSN = {0925-1022},
	MRCLASS = {94A60 (11T71 94C10)},
	MRNUMBER = {2438456},
	DOI = {10.1007/s10623-008-9194-6},
	URL = {https://doi.org/10.1007/s10623-008-9194-6},
}

@book {carlet2021book,
	AUTHOR = {Carlet, Claude},
	TITLE = {Boolean functions for cryptography and coding theory},
	PUBLISHER = {Cambridge University Press},
	ADDRESS = {New York},
	YEAR = {2020},
	PAGES = {xiv+562},
	ISBN = {978-1-108-47380-4; [9781108606806]},
	MRCLASS = {94A60 (06E30 11T71 94D10)},
	MRNUMBER = {4625791},
	DOI = {10.1017/9781108606806},
}

@article {carlet2025generalizations,
	AUTHOR = {Carlet, Claude},
	TITLE = {Two generalizations of almost perfect nonlinearity},
	JOURNAL = {J. Cryptology},
	FJOURNAL = {Journal of Cryptology. The Journal of the International
	Association for Cryptologic Research},
	VOLUME = {38},
	YEAR = {2025},
	NUMBER = {2},
	PAGES = {Paper No. 20, 32},
	ISSN = {0933-2790},
	MRCLASS = {94A60},
	MRNUMBER = {4870858},
	DOI = {10.1007/s00145-025-09538-5},
	URL = {https://doi.org/10.1007/s00145-025-09538-5},
}

@article {carlet2025inverse,
	AUTHOR = {Carlet, Claude},
	TITLE = {On the vector subspaces of {$\mathbb {F}_{2^n}$} over which the
	multiplicative inverse function sums to zero},
	JOURNAL = {Des. Codes Cryptogr.},
	FJOURNAL = {Designs, Codes and Cryptography. An International Journal},
	VOLUME = {93},
	YEAR = {2025},
	NUMBER = {4},
	PAGES = {1237--1254},
	ISSN = {0925-1022},
	MRCLASS = {11T06 (12E05 12E10)},
	MRNUMBER = {4894915},
	DOI = {10.1007/s10623-024-01531-6},
	URL = {https://doi.org/10.1007/s10623-024-01531-6},
}

@incollection {carlet2025tDegree,
    AUTHOR = {Carlet, Claude},
     TITLE = {A notion on {S}-boxes for a partial resistance to some
              integral attacks},
 BOOKTITLE = {Arithmetic of finite fields},
    SERIES = {Lecture Notes in Comput. Sci.},
    VOLUME = {16611},
     PAGES = {221--238},
     ADDRESS = {Cham},
 PUBLISHER = {Springer},
      YEAR = {2026},
      ISBN = {978-3-032-27573-8; 978-3-032-27574-5},
   MRCLASS = {11T71 (94A60)},
  MRNUMBER = {5087163},
       DOI = {10.1007/978-3-032-27574-5_14},
       URL = {https://doi.org/10.1007/978-3-032-27574-5_14},
}

@article{carletfeukouasalagean2025,
	author = {Carlet, Claude and Feukoua, Serge and S{\u a}l{\u a}gean, Ana},
	doi = {10.1007/s10623-025-01702-z},
	journal = {Des. Codes Cryptogr.},
	number = {11},
	pages = {4799--4832},
	title = {The stability of the algebraic degree of {B}oolean functions when restricted to affine spaces},
	url = {https://doi.org/10.1007/s10623-025-01702-z},
	volume = {93},
	year = {2025}
}

@misc{cheng2026preprint,
	title={Counting zero-sum subspaces for the multiplicative inverse function}, 
	author={Kaimin Cheng},
	year={2026},
	eprint={2610.06445},
	archivePrefix={arXiv},
	primaryClass={math.NT},
	url={https://arxiv.org/abs/2610.06445}, 
}

@article {ebeling2024,
	AUTHOR = {Ebeling, Alyssa and Hou, Xiang-dong and Rydell, Ashley and
	Zhao, Shujun},
	TITLE = {On sum-free functions},
	JOURNAL = {Finite Fields Appl.},
	FJOURNAL = {Finite Fields and their Applications},
	VOLUME = {110},
	YEAR = {2026},
	PAGES = {Paper No. 102744, 32},
	ISSN = {1071-5797,1090-2465},
	MRCLASS = {11G25 (11T06 11T71 94D10)},
	MRNUMBER = {4975424},
	DOI = {10.1016/j.ffa.2025.102744},
	URL = {https://doi.org/10.1016/j.ffa.2025.102744},
}

@article {gillotlangevin2023,
	AUTHOR = {Gillot, Val\'{e}rie and Langevin, Philippe},
	TITLE = {Classification of some cosets of the {R}eed-{M}uller code},
	JOURNAL = {Cryptogr. Commun.},
	FJOURNAL = {Cryptography and Communications. Discrete Structures, Boolean
	Functions and Sequences},
	VOLUME = {15},
	YEAR = {2023},
	NUMBER = {6},
	PAGES = {1129--1137},
	ISSN = {1936-2447,1936-2455},
	MRCLASS = {11T71 (94D10)},
	MRNUMBER = {4663601},
	MRREVIEWER = {Steven\ T.\ Dougherty},
	DOI = {10.1007/s12095-023-00652-4},
	URL = {https://doi.org/10.1007/s12095-023-00652-4},
}

@misc{heering2026preprint,
	title={On {R}eed-{M}uller subcodes, {G}rassmannian partitions and sum-free functions}, 
	author={Philipp Heering and Christian Kaspers and Vladislav Taranchuk},
	year={2026},
	eprint={2605.22958},
	archivePrefix={arXiv},
	primaryClass={cs.IT},
	url={https://arxiv.org/abs/2605.22958}, 
}

@article {hou1996,
	AUTHOR = {Hou, Xiang-dong},
	TITLE = {{${\textrm GL}(m,2)$} acting on {$R(r,m)/R(r-1,m)$}},
	JOURNAL = {Discrete Math.},
	FJOURNAL = {Discrete Mathematics},
	VOLUME = {149},
	YEAR = {1996},
	NUMBER = {1-3},
	PAGES = {99--122},
	ISSN = {0012-365X,1872-681X},
	MRCLASS = {94B05 (20B25)},
	MRNUMBER = {1375102},
	MRREVIEWER = {Jonathan\ I.\ Hall},
	DOI = {10.1016/0012-365X(94)00342-G},
	URL = {https://doi.org/10.1016/0012-365X(94)00342-G},
}

@article {houzhao2025a,
	AUTHOR = {Hou, Xiang-dong and Zhao, Shujun},
	TITLE = {Two absolutely irreducible polynomials over {$\Bbb{F}_2$} and
	their applications to a conjecture by {C}arlet},
	JOURNAL = {Finite Fields Appl.},
	FJOURNAL = {Finite Fields and their Applications},
	VOLUME = {109},
	YEAR = {2026},
	PAGES = {Paper No. 102713, 17},
	ISSN = {1071-5797,1090-2465},
	MRCLASS = {11G25 (11T06 11T71 94D10)},
	MRNUMBER = {4942688},
	MRREVIEWER = {N.\ L.\ Manev},
	DOI = {10.1016/j.ffa.2025.102713},
	URL = {https://doi.org/10.1016/j.ffa.2025.102713},
}

@article {houzhao2025b,
	AUTHOR = {Hou, Xiang-dong and Zhao, Shujun},
	TITLE = {On a conjecture about the sum-freedom of the binary
	multiplicative inverse function},
	JOURNAL = {Des. Codes Cryptogr.},
	FJOURNAL = {Designs, Codes and Cryptography. An International Journal},
	VOLUME = {94},
	YEAR = {2026},
	NUMBER = {4},
	PAGES = {Paper No. 86},
	ISSN = {0925-1022,1573-7586},
	MRCLASS = {11G20 (11T06 11T71 94D10)},
	MRNUMBER = {5058034},
	DOI = {10.1007/s10623-026-01819-9},
	URL = {https://doi.org/10.1007/s10623-026-01819-9},
}

@misc{kaspers2026WCC,
	title={Nonvanishing $k$-flats of {B}oolean and vectorial functions},
	author={Christian Kaspers},
	year={2026},
	eprint={2603.28266},
	archivePrefix={arXiv},
	primaryClass={math.CO},
	url={https://arxiv.org/abs/2603.28266}, 
}

@incollection {kavutetal2006,
	AUTHOR = {Kavut, Sel\c{c}uk and Maitra, Subhamoy and Sarkar, Sumanta and
	Y\"{u}cel, Melek D.},
	TITLE = {Enumeration of 9-variable rotation symmetric {B}oolean
	functions having nonlinearity {$>240$}},
	BOOKTITLE = {Progress in cryptology---{INDOCRYPT} 2006},
	SERIES = {Lecture Notes in Comput. Sci.},
	VOLUME = {4329},
	PAGES = {266--279},
	PUBLISHER = {Springer},
	ADDRESS = {Berlin},
	YEAR = {2006},
	ISBN = {978-3-540-49767-7; 3-540-49767-6},
	MRCLASS = {94A60 (94B75 94C10)},
	MRNUMBER = {2454915},
	DOI = {10.1007/11941378_19},
}

@article {kavut2010,
	AUTHOR = {Kavut, Sel\c{c}uk and Y\"{u}cel, Melek D.},
	TITLE = {9-variable {B}oolean functions with nonlinearity 242 in the
	generalized rotation symmetric class},
	JOURNAL = {Inform. and Comput.},
	FJOURNAL = {Information and Computation},
	VOLUME = {208},
	YEAR = {2010},
	NUMBER = {4},
	PAGES = {341--350},
	ISSN = {0890-5401,1090-2651},
	MRCLASS = {94C10},
	MRNUMBER = {2640837},
	DOI = {10.1016/j.ic.2009.12.002},
	URL = {https://doi.org/10.1016/j.ic.2009.12.002},
}

@misc{khoruzhii2026,
	title={Classification of {B}oolean cubic forms in ten variables}, 
	author={Kirill Khoruzhii and Patrick Gelß and Sebastian Pokutta},
	year={2026},
	eprint={2606.28473},
	archivePrefix={arXiv},
	primaryClass={math.NT},
	url={https://arxiv.org/abs/2606.28473}, 
}

@incollection {langevinleander2008,
	AUTHOR = {Langevin, Philippe and Leander, Gregor},
	TITLE = {Classification of {B}oolean quartic forms in eight variables},
	BOOKTITLE = {Boolean functions in cryptology and information security},
	SERIES = {NATO Sci. Peace Secur. Ser. D Inf. Commun. Secur.},
	VOLUME = {18},
	PAGES = {139--147},
	PUBLISHER = {IOS},
	ADDRESS = {Amsterdam},
	YEAR = {2008},
	ISBN = {978-1-58603-878-6},
	MRCLASS = {94C10},
	MRNUMBER = {2581571},
}

@misc{langevin2009, 
	author={Langevin, Philippe},
	url={https://langevin.univ-tln.fr/project/agl/agl.html}, 
	title={Classification of {B}oolean functions under the affine group}, 
	year={2009}
}

@misc{langevin2018, 
	author={Langevin, Philippe},
	url={https://langevin.univ-tln.fr/project/rm832/rm832.html}, 
	title={Classification of {RM}(3,8)/{RM}(1,8)}, 
	year={2018}
}

@article {li2020,
	AUTHOR = {Li, Shuxing and Meidl, Wilfried and Polujan, Alexandr and
	Pott, Alexander and Riera, Constanza and St\u{a}nic\u{a}, Pantelimon},
	TITLE = {Vanishing flats: a combinatorial viewpoint on the planarity of
	functions and their application},
	JOURNAL = {IEEE Trans. Inform. Theory},
	FJOURNAL = {Institute of Electrical and Electronics Engineers.
	Transactions on Information Theory},
	VOLUME = {66},
	YEAR = {2020},
	NUMBER = {11},
	PAGES = {7101--7112},
	ISSN = {0018-9448},
	MRCLASS = {94D10},
	MRNUMBER = {4173630},
	MRREVIEWER = {Marco Calderini},
	DOI = {10.1109/TIT.2020.3002993},
	URL = {https://doi.org/10.1109/TIT.2020.3002993},
}

@article {likaleyski2024,
	AUTHOR = {Li, Kangquan and Kaleyski, Nikolay},
	TITLE = {Two new infinite families of {APN} functions in trivariate
	form},
	JOURNAL = {IEEE Trans. Inform. Theory},
	FJOURNAL = {Institute of Electrical and Electronics Engineers.
	Transactions on Information Theory},
	VOLUME = {70},
	YEAR = {2024},
	NUMBER = {2},
	PAGES = {1436--1452},
	ISSN = {0018-9448,1557-9654},
	MRCLASS = {94D10},
	MRNUMBER = {4703723},
	MRREVIEWER = {Jos\'{e}\ Luis\ Verdegay},
	DOI = {10.1109/tit.2023.3313148},
	URL = {https://doi.org/10.1109/tit.2023.3313148},
}

@book{macwilliamssloane1977,
	author    = {MacWilliams, F. J. and Sloane, N. J. A.},
	title     = {The Theory of Error-Correcting Codes},
	series    = {North-Holland Mathematical Library},
	volume    = {16},
	publisher = {North-Holland},
	address   = {Amsterdam},
	year      = {1977},
	pages     = {xii+762},
	isbn      = {978-0-444-85009-6}
}

@article {magma,
	AUTHOR = {Bosma, Wieb and Cannon, John and Playoust, Catherine},
	TITLE = {The {M}agma algebra system. {I}. {T}he user language},
	JOURNAL = {J. Symbolic Comput.},
	FJOURNAL = {Journal of Symbolic Computation},
	VOLUME = {24},
	YEAR = {1997},
	NUMBER = {3-4},
	PAGES = {235--265},
	ISSN = {0747-7171},
	MRCLASS = {68Q40},
	MRNUMBER = {MR1484478}
}

@article {maiorana1991,
	AUTHOR = {Maiorana, James A.},
	TITLE = {A classification of the cosets of the {R}eed-{M}uller code
	{$\mathscr{R}(1,6)$}},
	JOURNAL = {Math. Comp.},
	FJOURNAL = {Mathematics of Computation},
	VOLUME = {57},
	YEAR = {1991},
	NUMBER = {195},
	PAGES = {403--414},
	ISSN = {0025-5718},
	MRCLASS = {94B05 (94-04 94B35)},
	MRNUMBER = {1079027},
	MRREVIEWER = {E. F. Assmus, Jr.},
	DOI = {10.2307/2938682},
	URL = {https://doi.org/10.2307/2938682},
}

@article {maitra2002,
	AUTHOR = {Maitra, Subhamoy and Sarkar, Palash},
	TITLE = {Cryptographically significant {B}oolean functions with five
	valued {W}alsh spectra},
	JOURNAL = {Theoret. Comput. Sci.},
	FJOURNAL = {Theoretical Computer Science},
	VOLUME = {276},
	YEAR = {2002},
	NUMBER = {1-2},
	PAGES = {133--146},
	ISSN = {0304-3975,1879-2294},
	MRCLASS = {94A60 (94C10)},
	MRNUMBER = {1896350},
	DOI = {10.1016/S0304-3975(01)00196-7},
	URL = {https://doi.org/10.1016/S0304-3975(01)00196-7},
}

@article {meidlpolujanpott2023,
	AUTHOR = {Meidl, Wilfried and Polujan, Alexandr and Pott, Alexander},
	TITLE = {Linear codes and incidence structures of bent functions and
	their generalizations},
	JOURNAL = {Discrete Math.},
	FJOURNAL = {Discrete Mathematics},
	VOLUME = {346},
	YEAR = {2023},
	NUMBER = {1},
	PAGES = {Paper No. 113157, 22},
	ISSN = {0012-365X,1872-681X},
	MRCLASS = {94D10 (94B05)},
	MRNUMBER = {4481196},
	MRREVIEWER = {Pantelimon\ St\u{a}nic\u{a}},
	DOI = {10.1016/j.disc.2022.113157},
	URL = {https://doi.org/10.1016/j.disc.2022.113157},
}

@incollection{nyberg1994,
	AUTHOR = {Nyberg, Kaisa},
	TITLE = {Differentially uniform mappings for cryptography},
	BOOKTITLE = {Advances in cryptology---{EUROCRYPT} '93 ({L}ofthus, 1993)},
	SERIES = {Lecture Notes in Comput. Sci.},
	number = {765},
	PAGES = {55--64},
    ADDRESS = {Berlin},
	PUBLISHER = {Springer},
	YEAR = {1994},
	ISBN = {3-540-57600-2},
	MRCLASS = {94A60},
	MRNUMBER = {1290329},
	DOI = {10.1007/3-540-48285-7_6},
}

@article {salagean2023,
	AUTHOR = {S\u{a}l\u{a}gean, Ana and Reyes-Paredes, Percy},
	TITLE = {Probabilistic estimation of the algebraic degree of {B}oolean
	functions},
	JOURNAL = {Cryptogr. Commun.},
	FJOURNAL = {Cryptography and Communications. Discrete Structures, Boolean
	Functions and Sequences},
	VOLUME = {15},
	YEAR = {2023},
	NUMBER = {6},
	PAGES = {1199--1215},
	ISSN = {1936-2447,1936-2455},
	MRCLASS = {94D10 (11T06 94A60)},
	MRNUMBER = {4663604},
	MRREVIEWER = {Duy\ Ho},
	DOI = {10.1007/s12095-023-00660-4},
	URL = {https://doi.org/10.1007/s12095-023-00660-4},
}

@article {salagean2026_bounds,
	AUTHOR = {S\u{a}l\u{a}gean, Ana and Reyes-Paredes, Percy},
	TITLE = {Bounds for the average degree-{$k$} monomial density of
	{B}oolean functions},
	JOURNAL = {Cryptogr. Commun.},
	FJOURNAL = {Cryptography and Communications. Discrete Structures, Boolean
	Functions and Sequences},
	VOLUME = {18},
	YEAR = {2026},
	NUMBER = {1},
	PAGES = {187--211},
	ISSN = {1936-2447,1936-2455},
	MRCLASS = {94A60},
	MRNUMBER = {5014652},
	DOI = {10.1007/s12095-025-00839-x},
	URL = {https://doi.org/10.1007/s12095-025-00839-x},
}

@article {salagean2026_GAPN,
	AUTHOR = {S\u{a}l\u{a}gean, Ana and Kaleyski, Nikolay and \"{O}zbudak,
	Ferruh},
	TITLE = {Testing generalized affine equivalence and applications to the
	classification of {GAPN} functions},
	JOURNAL = {Cryptogr. Commun.},
	FJOURNAL = {Cryptography and Communications. Discrete Structures, Boolean
	Functions and Sequences},
	VOLUME = {18},
	YEAR = {2026},
	NUMBER = {3},
	PAGES = {763--784},
	ISSN = {1936-2447,1936-2455},
	MRCLASS = {94D10},
	MRNUMBER = {5014665},
	DOI = {10.1007/s12095-025-00852-0},
	URL = {https://doi.org/10.1007/s12095-025-00852-0},
}

\newpage
\appendix
\section{Boolean functions with a large number of nonvanishing $k$-flats in small dimensions}
\label{appendix}

This appendix lists Boolean functions with many nonvanishing $2$-flats up to EA-equivalence (\cref{tab:k=2}) and gives a partial classification of maximally $(k,d)$-nonvanishing functions for $5\le n\le 9$ and $3\le k\le n-2$ up to degree-$(k-1)$ equivalence (\cref{tab:dimension_5-9}). We also present all maximally $(3,3)$-nonvanishing functions in ten variables up to degree-$2$ equivalence (\cref{tab:dimension_10}). For a monomial $x_{i_1}\cdots x_{i_d}$, we write $i_1\dots i_d$ in the tables.\par 

Besides that, we present the $k$-nonvanishing spectra of the $k$th-order sum-free functions $F_{k,j}$ from \cref{eq:Carlet-family} for small $n$ and selected $k$ (\cref{tab:spectra}). Recall that $F_{k,j}$ and $F_{k,n-j}$ are linearly equivalent. Therefore, we only list $j\le \lfloor\frac{n}{2}\rfloor$.

\begin{table}[h]
	\centering
    \small
	\caption{Boolean functions with many nonvanishing $2$-flats up to EA-equivalence. If $f$ is confirmed maximally $2$-nonvanishing, then $\nu_2(f)$ is in bold face.}
	\label{tab:k=2}
	\begin{tabular}{clcrr}
		\midrule\midrule
		$n$ & $f(x_1,\dots,x_n)$ & $\degalg(f)$ & $\nu_{2}(f)$ &
		$\add_2(f)$ \\[3pt]
		\midrule\midrule

		4
		& $12+34$ (unique bent function)
		& 2
		& \textbf{80}& $\frac{4}{7} \approx .57143$ \\

        \midrule

        \multirow{2}{*}[-2pt]{5}
		& $1234+145+12+34$
		& 4
		& \textbf{648} & $\frac{81}{155} \approx .52258$ \\[3pt]
		& all semi-bent functions
		& $\le 3$
		& 640 & $\frac{16}{31} \approx .51613$ \\

        \midrule

        6
        & all bent functions
        & $\le 3$
		& \textbf{5\,376} & $\frac{16}{31} \approx .51613$ \\

        \midrule

        \multirow{3}{*}[-6pt]{7}
		& function from \cite[Theorem~9]{maitra2002}
		& 5
		& 43\,072 & $\frac{1346}{2667} \approx .50469$ \\[6pt]
		& function from \cite[Theorem~7]{maitra2002}
		& 6
		& 43\,064 & $\frac{769}{1524} \approx .50459$ \\[6pt]
		& all semi-bent functions
		& $\le 4$
		& 43\,008 & $\frac{64}{127} \approx .50394$ \\
        \midrule

        8
        & all bent functions
        & $\le 4$
		&\textbf{348\,160} & $\frac{64}{127} \approx .50394$ \\
        \midrule

        \multirow{7}{*}[-18pt]{9}
		& functions 1--3 with $\nl(f) = 242$ from \cite{kavut2010}
		& 7
		& 2\,789\,440 & $\frac{8717}{17374} \approx .50173$ \\[6pt]
		& function 4 with $\nl(f) = 242$ from \cite{kavut2010}
		& 7
		& 2\,789\,048 & $\frac{348631}{694960} \approx .50166$ \\[6pt]
		& function 5 with $\nl(f) = 242$ from \cite{kavut2010}
		& 7
		& 2\,788\,816 & $\frac{10253}{20440} \approx .50161$ \\[6pt]
		& functions 1--2 with $\nl(f) = 241$ from \cite{kavutetal2006}
		& 9
		& 2\,788\,555 & $\frac{79673}{158848} \approx .50157$ \\[6pt]
		& function with $\nl(f)=240$ from \cite[Theorem~9]{maitra2002}
		& 7
		& 2\,785\,728 & $\frac{43527}{86870} \approx .50106$ \\[6pt]
		& function with $\nl(f)=240$ from \cite[Theorem~7]{maitra2002}
		& 8
		& 2\,785\,560 & $\frac{69639}{138992} \approx .50103$ \\[6pt]
		& all semi-bent functions
		& $\le 5$
		& 2\,785\,280 & $\frac{256}{511} \approx .50098$ \\
		\midrule

        10
        & all bent functions
		& $\le 5$
		& \textbf{22\,347\,776} & $\frac{256}{511} \approx .50098$ \\
		\midrule\midrule
	\end{tabular}
\end{table}

\begin{table}[h]
	\centering
    \small
	\caption{Partial classification of maximally $(k,d)$-nonvanishing $n$-variable Boolean functions for $n=5,\dots,9$ and $k=3,\dots,n-2$ up to degree $(k-1)$ equivalence. If $f$ is confirmed maximally $k$-nonvanishing, then $\nu_k(f)$ is in bold face. Pairs of complements occurring in this list are marked by $^\star$. For $k=n-2$, complements of bent functions are marked by $^b$, complements of semi-bent functions by $^{sb}$.}
	\label{tab:dimension_5-9}
	\begin{tabular}{ccclrr}
		\midrule\midrule
		$n$ & $k$ & $d$ & $f(x_1,\dots,x_n)$ & $\nu_{k}(f)$ &
		$\add_k(f)$ \\[3pt]
		\midrule\midrule

        \multirow{2}{*}{5}
		&\multirow{2}{*}{3}
        &\multirow{2}{*}{$5$}
		& $123+145\:^{sb},$
		& \multirow{2}{*}{\textbf{320}} & \multirow{2}{*}{$\frac{16}{31} \approx .51613$} \\
		&&& $1234+235+145$
		&  & \\
		
		\midrule
		
		\multirow{3}{*}[-4pt]{6}
		&\multirow{2}{*}{3}
        &\multirow{2}{*}{$6$}
		& $135+146+235+236+245,$
		&\multirow{2}{*}{\textbf{5\,760}} & \multirow{2}{*}{$\frac{16}{31} \approx .51613$} \\
		&&& $1234+135+146+235+236+245$
		& & \\
		\cmidrule(lr){2-6}
		
		&4
        &6
		& $1234+1256+3456\:^{b}$
		& \textbf{1\,344} & $\frac{16}{31} \approx .51613$ \\
		\midrule
		
		\multirow{5}{*}[-5pt]{7}
		&\multirow{2}{*}{3}&
		\multirow{2}{*}{4}
		& $127+134+135+146+234+247+457\:^{\star}$,
		& \multirow{2}{*}{96\,256} & \multirow{2}{*}{$\frac{6016}{11811} \approx .50936$} \\
		&&& $4567+146+157+246+247+256+345$
		& &\\
		\cmidrule(rl){2-6}
		
		&4 & 7
		& $1236+1356+1567+2357+2467+2567+3456\:^{\star}$
		& \textbf{48\,128} & $\frac{6016}{11811} \approx .50936$ \\
		\cmidrule(rl){2-6}
		
		&\multirow{2}{*}{5} & \multirow{2}{*}{7}
		& $12367+12457+13456\:^{sb},$
		& \multirow{2}{*}{\textbf{5\,376}} & \multirow{2}{*}{$\frac{64}{127} \approx .50394$} \\
		&&& $123456+12567+13467+23457 $
		& & \\
		\midrule
		
		\multirow{12}{*}[-10pt]{8}
		&3 &$3$
		& $147 + 156 + 237 + 246 + 345 + 368 + 478 + 578\:^{\star}$
		& 1\,564\,672 & $\frac{48896}{97155} \approx .50328$ \\
		\cmidrule(lr){2-6}
		
		&\multirow{2}{*}{4} &\multirow{2}{*}{4}
		& $1246+1258+1358+1348+1356+1678$
		& 1\,636\,352 & $\frac{6016}{11811} \approx .50936$ \\
		&&& \quad $+\: 2345+2467+2478+2567+3467+3578$
		& &\\
		\cmidrule(lr){2-6}
		
		&\multirow{8}{*}{5}
		&\multirow{8}{*}{6}
		& $12346 + 12356 + 12457 + 12678 + 13578$
		& \multirow{8}{*}{391\,168} & \multirow{8}{*}{$\frac{48896}{97155} \approx .50328$} \\
		&&& \quad $+\: 14568 + 23478 + 23568\:^{\star},$ & & \\
		&&& $123458 + 12346 + 12356 + 12457 + 12678$ & & \\
		&&& \quad $+\: 13578 + 14568 + 23478 + 23568,$ & & \\
		&&& $123467+123478+123568+124567+12345$ & & \\
		&&& \quad $+\:12346+12356+12456+12467+12567$ & & \\
		&&& \quad $+\:13468+13567+14578+23467+23468$ & & \\
		&&& \quad $+\:23567+23578+24568$ & & \\
		\cmidrule(lr){2-6}
		
		&6&6
		& $123456+123478+125678+345678\:^{b}$
		& 21\,760 & $\frac{64}{127} \approx 0.50394$\\

		\midrule
		
		\multirow{7}{*}{9}
		&\multirow{7}{*}{3} &\multirow{7}{*}{3}
		& $123+125+126+135+137+138+139$
		& 25\,378\,816 & $\frac{396544}{788035} \approx .50321$ \\
		&&& \quad $+\:145+147+148+156+159+168+169$ & & \\
		&&& \quad $+\:178+189+235+239+247+248+257$ & & \\
		&&& \quad $+\:268+269+279+289+346+347+349$ & & \\
		&&& \quad $+\:356+359+367+369+378+389+458$ & & \\
		&&& \quad $+\:467+478+479+569+579+678+679$ & & \\
		&&& \quad $+\:689+789$ & &\\
		\midrule\midrule
	\end{tabular}
\end{table}

\begin{table}[h]
	\centering
    \small
	\caption{Maximally $(3,3)$-nonvanishing $10$-variable Boolean functions.}
	\label{tab:dimension_10}
	\begin{tabular}{ccclrr}
		\midrule\midrule
		$n$ & $k$ & $d$ & $f(x_0,\dots,x_{9})$ & $\nu_{3}(f)$ &
		$\add_3(f)$ \\[3pt]
		\midrule\midrule

        \multirow{16}{*}{10}        
		&\multirow{16}{*}{3} &\multirow{16}{*}{3}
		& $019+028+036+048+057+138+147$& \multirow{16}{*}{406\,847\,488} & \multirow{16}{*}{$\frac{3178496}{6347715} \approx .50073$} \\
		&&&\quad $+\:156+178+279+469+589+678$, & & \\
		
		&&&$015+019+023+045+048+069+124$& & \\
		&&&\quad$+\:136+145+189+345+347+378+467$& & \\
		&&&\quad$+\:568+579$,&&\\
		
		&&&$029+037+048+056+079+128+145$&&\\
		&&&\quad$+\:148+169+234+257+479+678+679$,&&\\
		
		&&&$018+026+034+059+124+156+179$& & \\
		&&&\quad$+\:235+249+289+368+456+458+469$& & \\
		&&&\quad$+\:678$,& & \\
		
		&&&$015+024+079+128+137+169+179$& & \\
		&&&\quad$+\:235+236+267+348+456+468+589$& & \\
		&&&\quad$+\:678+679$,& & \\
		
		&&&$015+025+026+034+078+128+147$& & \\
		&&&\quad$+\:236+245+279+357+369+456+468$& & \\
		&&&\quad$+\:579+589$& & \\
		
		\midrule\midrule
	\end{tabular}
\end{table}

\begin{table}[t]
    \centering
    \small
    \caption{$k$-nonvanishing spectra of $k$th-order sum-free functions $F_{k,j}$ from \cref{eq:Carlet-family} for small values of $n$ and selected values of $k$. Numbers corresponding to confirmed maximally $k$-nonvanishing component functions are in bold face.}
    \label{tab:spectra}
    \begin{tabular}{cccl}
        \midrule\midrule
        $n$ & $k$ & $j$ & $\Nu_k(F_{k,j})$ \\[3pt]
        \midrule\midrule

        5 & 3 & $1,2$ & $\{\textbf{320}^{(31)}\}$\\
        \midrule

        \multirow{3}{*}{6}
        & 3 & $1$& $\{5\,504^{(9)}, 5\,632^{(27)}, \textbf{5\,760}^{(27)}\}$\\
        \cmidrule(lr){2-4}
        &4& $1$& $\{1\,280^{(21)}, \textbf{1\,344}^{(42)}\}$\\
        \midrule

        \multirow{3}{*}[-6pt]{7}
        &3&$1,2,3$&$\set{95\,232^{(127)}}$\\
        \cmidrule(lr){2-4}

        &4&$1,2,3$&$\set{47\,616^{(127)}}$\\
        \cmidrule(lr){2-4}

        &5&$1,2,3$&$\{\textbf{5\,376}^{(127)}\}$\\
        \midrule

        \multirow{4}{*}[-7pt]{8}
        &3&$1,3$&$\set{1\,560\,576^{(255)}}$\\
        \cmidrule(lr){2-4}

        &4&$1,3$&$\set{1\,605\,632^{(34)},1\,609\,728^{(68)},1\,611\,776^{(68)},1\,617\,920^{(68)}, 1\,619\,968^{(17)}}$\\
        \cmidrule(lr){2-4}

        &5&$1,3$&$\set{390\,144^{(255)}}$\\
        \cmidrule(lr){2-4}

        &6&$1,3$&$\set{21\,504^{(85)}, 21\,760^{(170)}}$\\
        \midrule

        9&3&$1,2,4$&$\set{25\,231\,360^{(73)}, 25\,264\,128^{(219)}, 25\,280\,512^{(219)}}$\\
        \midrule
        10&3&$1,3$&$\set{406\,650\,880^{(1023)}}$\\
        \midrule\midrule
    \end{tabular}
\end{table}

\end{document}